\documentclass[12pt,a4paper]{article}
\usepackage{fouriernc}

\usepackage{amsmath,mathrsfs,amsfonts,amssymb,caption,graphicx,xcolor,enumitem,natbib,bibentry,subcaption,setspace,algorithm,algorithmic,soul,tikz,multirow,array}
\usepackage[textwidth=15cm]{todonotes}
\usepackage[colorlinks=true,allcolors=blue]{hyperref} 
\usepackage{epigraph,amsthm}
\usepackage[most]{tcolorbox}
\usepackage{changepage}
\usepackage{ulem}

\newcommand{\N}{\mathbb{N}}
\newcommand{\R}{\mathbb{R}}
\renewcommand{\P}{\mathbb{P}}
\newcommand{\prob}{\mathbb{P}}
\newcommand{\E}{\mathbb{E}}
\newcommand{\val}{\text{val}}
\newcommand{\ep}{\varepsilon}
\newcommand{\mR}{\mathscr{R}}
\newcommand{\mO}{\mathcal{O}}
\newcommand{\Eqref}[1]{Eq.\,(\ref{#1})}

\renewenvironment{proof}[1][Proof]{\noindent\textbf{#1.} }{\ \rule{0.5em}{0.5em}\medskip}

\newcommand{\uv}{\underline{v}}
\newcommand{\ov}{\overline{v}}

\newtheorem{theorem}{Theorem}[section]

\newtheorem{example}[theorem]{Example}

\newtheorem{definition}[theorem]{Definition}

\newtheorem{lemma}[theorem]{Lemma}

\newtheorem{proposition}[theorem]{Proposition}
\newtheorem{remark}[theorem]{Remark}

\usepackage[sc,small,bf,center]{titlesec}

\usepackage[
  a4paper,
  top=1cm,
  bottom=2.3cm,
  left=2.2cm,
  right=2.2cm,
  includehead, includefoot,
  heightrounded, % to avoid spurious underfull messages
]{geometry} 
\newcommand{\black}{\color{black}}

\begin{document}
\title{Determinacy for Blackwell games\\ with unbounded payoff functions\footnote{We would like to thank Krishnendu Chatterjee, Michael Greinecker, Domenico Mergoni, Ed Plumb, and William Sudderth for useful discussions.
Solan acknowledges the support of the Israel Science Foundation grant \#211/22.
We thank OpenAI for providing access to ChatGPT through the ChatGPT for Academic Researchers programme.
}}
\author{Galit Ashkenazi-Golan\footnote{London School of Economics and Political Science, Houghton Street, London WC2A 2AE, UK. E-mail: galit.ashkenazi@gmail.com.}\and 
J\'{a}nos Flesch\footnote{Department of Quantitative Economics, 
Maastricht University, P.O.Box 616, 6200 MD, The Netherlands. E-mail: j.flesch@maastrichtuniversity.nl.}
\and Arkadi Predtetchinski\footnote{Department of Microeconomics and Public Economics, Maastricht University, P.O.Box 616, 6200 MD, 
The Netherlands. E-mail: a.predtetchinski@maastrichtuniversity.nl.}\and 
Eilon Solan\footnote{School of Mathematical Sciences, Tel-Aviv University, Tel-Aviv, Israel, 6997800. E-mail: eilons@tauex.tau.ac.il.}
\and
Omri Nisan Solan\footnote{Institute for Advanced Study and Department of Mathematics, Princeton University, Princeton, NJ, 08544.
Email: omri.nisan.solan@gmail.com.}}
\maketitle
\begin{abstract}
Blackwell games are two-player zero-sum games of  infinite duration, where at each stage the two players simultaneously choose actions from their finite action sets, and the payoff is a Borel-measurable function of the resulting infinite sequence of actions. Martin [1998] proved that if the payoff function is bounded, the game is determined: it admits a value and, for any $\ep>0$, each player has an $\ep$-optimal strategy. 

We extend Martin's result to Blackwell games where the payoff function is one-sidedly unbounded: bounded below but unbounded above, or bounded above but unbounded below. Our result holds even when the payoff is allowed to be infinity or minus infinity. We discuss two applications of our results: (i) We show the existence of $\ep$-equilibrium in multiplayer repeated games with one-sidedly unbounded and tail-measurable payoffs. (ii) We show that, in win-lose Blackwell games, a player has an almost surely winning strategy if and only if the opponent has no positive winning strategy. We also discuss extensions of our results to the setting of stochastic games, namely Blackwell games with an underlying state space.

When the payoff function of the Blackwell game is unbounded both below and above, as we show, there exists a strategy profile under which the expected payoff is not well defined, and hence determinacy of such games cannot be defined in the classical way. \smallskip
\end{abstract}

\section{Introduction}
Blackwell games, introduced by Blackwell [1969], are two-player zero-sum games of infinite duration. At each stage, the two players simultaneously choose actions from their finite action sets. The key feature of Blackwell games is that the payoff is general: it is a Borel-measurable function of the infinite sequence of actions. 

The literature on Blackwell games has focused on bounded payoff functions. A landmark result of Martin [1998] showed that every Blackwell game with a bounded payoff function is determined: it admits a value, and therefore, each player has an $\ep$-optimal strategy for every $\ep>0$. While Martin’s determinacy result originates in descriptive set theory, it plays a fundamental role in various other fields. 

In game theory, Maitra and Sudderth [1998] extended Martin's result to stochastic games, i.e., Blackwell games in which a payoff-relevant state parameter evolves stochastically stage by stage, depending on the chosen actions of the players. The results of Martin [1998] and Maitra and Sudderth [1998], along with their proof techniques, played a key role in advancing the theory of multiplayer dynamic games with general payoff functions (e.g.,~Ashkenazi-Golan, Flesch, Predtetchinski and Solan [2022], Flesch and Solan [2023,2024], Solan [2025],
and the references therein). In verification theory, especially in the context of reactive synthesis, Martin's result and its extension by Maitra and Sudderth are used to establish the value with respect to so-called $\omega$-regular objectives (e.g.,~Apt and Gr\"{a}del [2011], Chatterjee and Henzinger [2012]).

In various models, however, it is natural to allow for payoff functions that are not bounded. 
For instance, the payoff can be the stage when a specific event occurs, or it can be the
number of times that this event occurs along the play. 
One of the most common payoff functions in the literature is the total payoff, that is,  
when
the payoff 
is generated
by summing up non-negative stage-rewards along the infinite play. 
This is the case, e.g.,
in the model of positive stochastic games (e.g., Filar and Vrieze [2012], Ja\'{s}kiewicz and Nowak [2016], Flesch, Predtetchinski and Sudderth [2020]) and in models of verification theory (e.g.,~Brázdil, Kučera and Novotný [2012], 
Bose, Ibsen-Jensen, Purser, Totzke and Vandenhove [2024], 
Brihaye, Bruyère and Reghem [2023]). Stochastic games also have unbounded payoffs when they arise from discounted robust control problems (cf.~Ja\'{s}kiewicz and Nowak [2011]) or resource extraction problems (cf.~Sylenko [2022]).

Therefore, the question arises whether, or under which conditions, the determinacy of Blackwell games remains valid when the payoff function is unbounded. The goal of this paper is to provide answers to this question.\medskip

\noindent\textbf{Our contribution.} For the exposition of our results, we call a payoff function \textit{one-sidedly unbounded} if it is bounded below but unbounded above, or bounded above but unbounded below;
and we call a payoff function \textit{two-sidedly unbounded} if it is unbounded both below and above.\smallskip\\
\textbf{[1] Determinacy of Blackwell games with one-sidedly unbounded payoff functions.}
We show that every Blackwell game with a one-sidedly unbounded Borel-measurable payoff function is determined: it admits a value, cf.~Theorem \ref{theorem-unbdet}. Consequently, (i) if the value is finite then each player has an $\ep$-optimal strategy, for all $\ep>0$, 
(ii) if the value is infinity then player 1 (and trivially, player 2) has a 0-optimal strategy, and (iii) if the value is minus infinity then player 2 (and trivially, player 1) has a 0-optimal strategy. Thus, Theorem \ref{theorem-unbdet} extends the determinacy result of Martin [1998] to one-sidedly unbounded payoff functions. 

A natural approach to studying Blackwell games with one-sidedly unbounded payoff functions  is to approximate the payoff function with a sequence of bounded payoff functions. However, as Example \ref{ex-noapprox} demonstrates, this approach fails: the value under the original payoff function can differ from the limit of the values under any sequence of bounded payoff functions approximating the payoff function from below. \black

Therefore, instead of such an approach, we prove Theorem \ref{theorem-unbdet} by adapting the proof of Maitra and Sudderth [1998] to one-sidedly unbounded payoffs.
To do so we need to overcome two challenges.
First, the proof of Maitra and Sudderth [1998]
uses the martingale convergence theorem,
whose hypotheses need not be satisfied when the submartingale is one-sidedly unbounded. 
We therefore provide a version of this theorem for pathwise-bounded submartingales satisfying an additional compactness condition, which is suitable for our purpose; \black see more in point [4] below.
Second, the proof of Maitra and Sudderth [1998]
specifically requires a uniform bound on the payoff. 
We will find a route that bypasses this assumption.
\color{black}

We show 
that
Theorem \ref{theorem-unbdet} extends to Blackwell games with one-sidedly unbounded payoff functions where infinity, or, respectively, minus infinity, is a payoff; cf.~Theorem \ref{theorem-payoffinf}. Payoff infinity is an essential part of various models in game theory and in verification theory; see, for instance, the references mentioned earlier for the total payoff and for the models with unbounded payoffs.\smallskip\\
\textbf{[2] Two applications of our results.} We apply our results in two different settings.\smallskip\\
\textbf{[2.1] Existence of $\ep$-equilibrium in repeated games with tail-measurable payoffs.} We apply Theorem \ref{theorem-unbdet} to show that every multi-player repeated game with one-sidedly unbounded and tail-measurable payoffs admits an $\ep$-equilibrium, for all $\ep>0$ (cf.~Theorem \ref{theorem-pnas}). This extends the result of  Ashkenazi-Golan, Flesch, Predtetchinski and Solan [2022], which assumed bounded  payoffs.\smallskip\\
\textbf{[2.2] Positive winning and surely winning strategies in win-lose Blackwell games.}
We apply Theorem \ref{theorem-payoffinf} to ``classical'' win-lose Blackwell games (cf.~Theorem \ref{cor-appwinningset}). These are Blackwell games with a given set $W$ of infinite sequences of actions such that the payoff is equal to 1 if the realized infinite sequence of actions is in $W$ (in this case player 1 wins), and it is 0 otherwise (in this case player 2 wins). In such a game, a strategy of a player is called \textit{positive winning} if it gives a positive probability of winning against any strategy of the opponent, and it is called \textit{almost surely winning} if it ensures probability~1 of winning against any strategy of the opponent. We show, by applying Theorem \ref{theorem-payoffinf}, that a player has an almost surely winning strategy if and only if the opponent has no positive winning strategy (cf.~Theorem \ref{cor-appwinningset}). In strongly related settings (see the discussion in Section \ref{sec-posalmwinning}), similar results have been proven in Chatterjee and Ibsen-Jensen [2015, Theorem 6] and Kiefer, Mayr, Shirmohammadi and Wojtczak [2017, Theorem 2]. Our proof is different though, and by applying Theorem \ref{theorem-payoffinf} we obtain a short and straightforward argument.\smallskip\\
\textbf{[3] Blackwell games with two-sidedly unbounded payoff functions.} We show that, in every Blackwell game with a two-sidedly unbounded payoff function, there is a strategy profile under which the expected payoff is not well defined (cf.~Theorem \ref{theorem-noexp}). This means that, generally, we cannot speak of value and determinacy in these games.\smallskip\\
\noindent\textbf{[4] A technical contribution: Pathwise-bounded submartingales.} As explained above, because the payoffs in the game are unbounded, in our proofs we cannot use the classical convergence results that are available for bounded sub- and supermartingales. We consider a non-negative submartingale on a 
probability space adapted to a given filtration. Crucial is the assumption that the submartingale is pathwise-bounded. This means that every sample path of the process is a bounded sequence.  We further assume that the collection of upper level sets of the process is a compact class. \black As we show by means of an example (cf.~Example~\ref{example:counter}), {these assumptions do not guarantee almost sure convergence}. Yet, we show that the expectation of the limit superior of a pathwise-bounded submartingale is at least the expectation of the initial random variable (cf.~Theorem~\ref{theorem-unbsubmart-limsup}). This suffices for the purpose of proving the determinacy of the Blackwell game.\medskip

\noindent\textbf{Organization of the paper.} In Section~\ref{sec-model} we present the model of Blackwell games. In Section~\ref{sec-example} we discuss an illustrative example. In Section~\ref{sec-mainresults} we state our main results. In Section~\ref{sec-app} we present two implications of our results. In Section~\ref{sec-proofs} we provide the proofs. Finally, in Section~\ref{sec-conc} we conclude with a few remarks and discuss extensions of our results to stochastic games, namely Blackwell games with an underlying state space. 

\section{The model}\label{sec-model}

Let $\N=\{0,1,2,\ldots\}$ and $\N^+=\{1,2,\ldots\}$.

\begin{definition}[\textbf{Blackwell game}]\label{def-blgame}
A \emph{Blackwell game} is a triple $G=(A,B,u)$, where:
\begin{itemize}
\item $A$ and $B$ are nonempty finite action sets for players 1 and 2, respectively. \\[0.1cm]
Let $\mR=(A\times B)^\N$ denote the set of runs, i.e., sequences $(a_0,b_0,a_1,b_1,\ldots)$ where $a_t\in A$ and $b_t\in B$ for all $t\in\N$. 
We endow the set $\mR$ with the product topology, where the action sets $A$ and $B$ have their natural discrete topologies. 
\item $u:\mR\to \R$ is a Borel-measurable payoff function.\\[0.1cm]
The payoff function $u$ is called \emph{bounded} if $u$ is bounded both below and above; $u$ is called \emph{one-sidedly unbounded} if it is bounded below but unbounded above, or bounded above but unbounded
below; and $u$ is called \emph{two-sidedly unbounded} if it is unbounded both below
and above.
\end{itemize}
The Blackwell game $G$ is called bounded, one-sidedly unbounded, or two-sidedly unbounded in accordance with the property of the payoff function $u$.
\end{definition}

For the sake of convenience, in the remainder of the paper, a bounded payoff function $u$ will have a lower bound $\underline{M}\in\R$ and upper bound $\overline{M}\in\R$, i.e., 
$u:\mR\to [\underline{M},\overline{M}]$.
Further, a one-sidedly unbounded payoff function will always refer to a payoff function 
$u:\mR\to [\underline{M},\infty)$,  and a one-sidedly unbounded Blackwell game will always refer to a Blackwell game with such a payoff function. Blackwell games in which the payoff function is bounded above and unbounded below can be translated to this case by changing the roles of the players.

The game is played in discrete time as follows. At each stage $t\in\N$,
the players select actions simultaneously:
player~1 selects an action $a_t\in A$ and player~2 selects an action $b_t\in B$.
The actions $a_t$ and $b_t$ are observed by both players. This induces a run 
$r = (a_0,b_0,a_1,b_1,\dots) \in \mR$
and a corresponding payoff $u(r)$. Player 1 aims to maximize the payoff, and player 2 aims to minimize it.

In the literature, various papers have studied bounded Blackwell games, cf.~the references in the introduction. In this paper we focus on unbounded (one-sidedly or two-sidedly) Blackwell games.

\begin{remark}[\textbf{Action sets depending on the stage and past actions}]\rm
In our model, the action sets $A$ and $B$ are independent of the stage and the past actions. 
This assumption is used to simplify the exposition, and all the statements and proofs below can be extended to action sets that are finite, yet depend on the stage and the past actions
selected by the players. $\blacklozenge$
\end{remark}

\noindent\textbf{Histories.} A \emph{history} at stage $t\in\N$ is a sequence $(a_0,b_0,\ldots,a_{t-1},b_{t-1})\in (A\times B)^{t}$. The set of histories at stage $t$ is denoted by $H_t$ and the set of histories is denoted by $H := \bigcup_{t=0}^\infty H_t$.

For two histories $h,h'\in H$, we write $h\preceq h'$ if $h'$ extends $h$ (with possibly $h=h'$), we write $h\prec h'$ if $h\preceq h'$ and $h\neq h'$, and we write $hh'$ for the concatenation of $h$ and $h'$. Similarly, for a history $h\in H$ and a run $r\in\mathscr{R}$, we write $h\prec r$ if $r$ extends $h$, and we write $hr$ for the concatenation of $h$ and $r$.

For every run $r = (a_0,b_0,a_1,b_1,\ldots)\in\mathscr{R}$ and every stage $t \in \N$,
we denote the prefix of $r$ 
after
stage $t$ by $r_{\leq t}:= (a_0,b_0,\ldots,a_{t},b_{t}) \in H$.\label{prn}
\medskip

\noindent\textbf{Subgames.} 
Each history induces a \emph{subgame}. Given a history $h\in H$, the subgame that starts at $h$ is the game $G_h = (A,B,u_{h})$ where $u_{h}(r) := u(hr)$ for each run $r\in\mathscr{R}$. The game $G_h$ can be viewed as the continuation of the game $G$ once history $h$ occurs.\medskip

\noindent\textbf{Mixed actions.}  
A \emph{mixed action} for player 1 is a probability distribution $x$ on $A$, and a mixed action for player 2 is a probability distribution $y$ on $B$. The sets of mixed actions for the players are denoted by $\Delta(A)$ and $\Delta(B)$, respectively.\medskip

\noindent\textbf{Strategies.}  
A (behavior) \emph{strategy} of player~1 is a function $\sigma: H \to \Delta(A)$, and a (behavior) strategy of player~2 is a function $\tau: H \to \Delta(B)$. The interpretation of $\sigma$ is that if history $h$ arises, then $\sigma$ selects an action according to the mixed action $\sigma(h)$; the interpretation of $\tau$ is similar.

A strategy $\sigma$ of player 1 is called \emph{pure} if for every history $h$ there is an action $a_h\in A$ such that $\sigma$ places probability 1 on $a_h$. Pure strategies 
of player 2 are defined analogously.
\medskip

\noindent\textbf{Expected payoffs.}
By Kolmogorov's extension theorem, each strategy profile $(\sigma,\tau)$ induces a unique probability measure $\P_{\sigma,\tau}$ on the Borel sets of $\mathscr{R}$. The corresponding expectation operator is denoted by $\E_{\sigma,\tau}$. 
The \emph{expected payoff} under the strategy profile $(\sigma,\tau)$ is
\[\E_{\sigma,\tau}[u]\,=\,\int_{r\in\mathscr{R}}u(r)\ \P_{\sigma,\tau}(dr),\]
which is well defined if $u$ is bounded or one-sidedly unbounded (as $u$ has a lower bound), and then we always have $\E_{\sigma,\tau}[u]\geq \underline M$. Note that when $u$ is one-sidedly unbounded, under some strategy profiles $(\sigma,\tau)$ we may\footnote{In fact, when $u$ is unbounded above, there always exists a strategy profile $(\sigma,\tau)$ with $\E_{\sigma,\tau}[u]=\infty$. The proof follows arguments similar to those used in the proof of Theorem \ref{theorem-noexp}.} have $\E_{\sigma,\tau}[u]=\infty$, see Example \ref{ex-exppayoffinfinity} below.

Given a history $h\in H$, in the subgame $G_h$ each strategy profile $(\sigma,\tau)$ similarly induces a unique probability measure $\P_{h,\sigma,\tau}$ on the Borel sets of $\mathscr{R}$.
The corresponding expectation operator is denoted by $\E_{h,\sigma,\tau}$. The expected payoff under strategy profile $(\sigma,\tau)$ in the subgame $G_h$ is
\[\E_{h,\sigma,\tau}[u]\,=\,\int_{r\in\mathscr{R}}u_{h}(r)\ \P_{h,\sigma,\tau}(dr),\]
which is well defined if $u$ is bounded or one-sidedly unbounded.

\begin{example}[\textbf{The expected payoff can be infinite}]\label{ex-exppayoffinfinity}\rm
Consider the following one-sidedly unbounded Blackwell game, which is essentially a 1-player game. Player 1's action set is $A=\{a,a'\}$, and player 2's action set is a singleton $B=\{b\}$. If $r\in\mR$ is a run in which player 1 played action $a'$ at stage $t$ for the first time, then the payoff is $u(r)=t$, whereas $u(a,b,a,b,\ldots)=0$. 

Consider the following strategy $\sigma$ for player 1: in every stage $2,4,8,16,\ldots$, the strategy $\sigma$ chooses both actions $a$ and $a'$ with probability $\frac{1}{2}$, and in all other stages $\sigma$ chooses action $a$. Then, $\sigma$ chooses action $a'$ at stage $2^t$ for the first time with probability $\frac{1}{2^t}$, for every $t\in \N^+$. In particular, with probability 1 the strategy $\sigma$ eventually chooses action $a'$. 
Denoting the only strategy of player 2 by $\tau$, we have
\[\E_{\sigma,\tau}[u]\,=\, \sum_{t\in\N^+}\tfrac{1}{2^t}\cdot 2^t\,=\,\infty,\]
showing that the expected payoff can be infinite. $\blacklozenge$
\end{example}

\begin{definition}[\textbf{Lower value, Upper value}] Consider a bounded or one-sidedly unbounded Blackwell game $G$. 
The \emph{lower value} (or maxmin value) of $G$ is 
\[\uv\,:=\,\sup_{\sigma}\Big[\inf_{\tau}\,\E_{\sigma,\tau}[u]\Big],\]
and the \emph{upper value} (or minmax value) of $G$ is 
\[\ov\,:=\,\inf_{\tau}\Big[\sup_{\sigma}\,\E_{\sigma,\tau}[u]\Big].\]
\end{definition}
We always have $\underline{M}\leq \uv\leq\ov$. Note that if $u$ is one-sidedly unbounded, $\uv$ and $\ov$ can be $\infty$. Indeed, for instance, in Example \ref{ex-exppayoffinfinity} we have $\uv=\ov=\infty$.

\begin{definition}[\textbf{Value, Determined game, $\ep$-optimal strategy}]\label{def-valdet} Consider a bounded or one-sidedly unbounded Blackwell game $G$.
If $\uv=\ov$, then $v:=\uv=\ov$ is called the \emph{value} of the game $G$, and $G$ is called \emph{determined}. 

Assume that the game $G$ has a finite value $v\in\R$. Then, a strategy $\sigma$ of player 1 is called \emph{$\ep$-optimal}, where $\ep\geq 0$, if $\E_{\sigma,\tau}[u]\,\geq\, v-\ep$ for all strategies $\tau$ of player 2. Similarly, a strategy $\tau$ of player 2 is called $\ep$-optimal if $\E_{\sigma,\tau}[u]\,\leq\, v+\ep$ for all strategies $\sigma$ of player 1.

Assume that the game $G$ has value $v=\infty$. Then, a strategy $\sigma$ of player 1 is called 0-optimal if $\E_{\sigma,\tau}[u]\,=\,\infty$ for all strategies $\tau$ of player 2; for completeness, each strategy of player 2 is called 0-optimal in this case. 
 \end{definition}

The following landmark result for bounded Blackwell games is proven in Martin [1998]; we also refer to Maitra and Sudderth [1998]. Both proofs rely on the boundedness of the payoff function, see Section \ref{sec-extendMartin} for more details.

\begin{theorem}[\textbf{Martin [1998]}]\footnote{Martin considered Borel-measurable payoff functions that take only two possible values. Yet, the extension to bounded Borel-measurable payoff functions is straightforward. See Maitra and Sudderth [1998] or Solan [2025].}
\label{theorem-martin}
Each bounded Blackwell game is determined.
\end{theorem}

The main goal of this paper is to examine the determinacy of unbounded (one-sidedly or two-sidedly) Blackwell games.

In one-sidedly unbounded Blackwell games, the following proposition provides a useful characterization of the value in terms of certain strategies of the players. The first part of the proposition examines the case when the value is finite, and the second part examines the case when the value is infinity.

\begin{proposition}[\textbf{Characterization of the value}]\label{prop-valuestr} Consider a one-sidedly unbounded Blackwell game $G$.
\begin{enumerate}
    \item[{[1]}] Let $w\in\R$. The value of $G$ is $w$ if and only if, for every $\ep>0$, player 1 has a strategy $\sigma$ such that for every strategy $\tau$ of player 2 we have $\E_{\sigma,\tau}[u]\,\geq\, w-\ep$, and player 2 has a strategy $\tau$ such that for every strategy $\sigma$ of player 1 we have $\E_{\sigma,\tau}[u]\,\leq\, w+\ep$.
    \item[{[2]}] The following are equivalent:
    \begin{enumerate}
        \item[{[i]}] The game $G$ has value $v=\infty$.
        \item[{[ii]}] For every $n\in\N$, player 1 has a strategy $\sigma$ such that for every strategy $\tau$ of player 2 we have $\E_{\sigma,\tau}[u]\,\geq\, n$.
        \item[{[iii]}] Player 1 has a strategy $\sigma$ such that for every strategy $\tau$ of player 2 we have $\E_{\sigma,\tau}[u]\,=\,\infty$.
    \end{enumerate}  
\end{enumerate}
\end{proposition}

\begin{proof} Part [1], the implication [2.i]$\Rightarrow$[2.ii], and the implication [2.iii]$\Rightarrow$[2.i] follow 
from the definitions. 

It remains to show the implication [2.ii]$\Rightarrow$[2.iii]. So, assume that [2.ii] holds. We follow the idea of Example \ref{ex-exppayoffinfinity}. 
For every $t\in\N^+$, player 1 has a strategy $\sigma_t$ (which is not necessarily pure) such that for every strategy $\tau$ of player 2 we have $\E_{\sigma_t,\tau}[u]\,\geq\, 2^t$. 
By Kuhn's theorem,
there is a strategy $\sigma$ of
player 1 such that for each strategy $\tau$ of player 2 we have 
$\P_{\sigma,\tau}=\sum_{t\in\N^+}\tfrac{1}{2^t}\cdot \P_{\sigma_t,\tau}$. 
This means that, 
regardless of the strategy of player 2, the strategy $\sigma$ induces the same behavior as playing the strategy $\sigma_t$ with probability $\frac{1}{2^t}$ in the entire game, for every $t\in\N^+$.
Intuitively, at the outset of the game player 1 chooses which of the strategies $(\sigma_t)_{t \in \N^+}$ to adopt, according to a geometric distribution.

Let $\tau$ be an arbitrary strategy of player 2. Then, 
\[\E_{\sigma,\tau}[u]\,=\, \sum_{t\in\N^+}\tfrac{1}{2^t}\cdot \E_{\sigma_t,\tau}[u]\,\geq\,\sum_{t\in\N^+}\tfrac{1}{2^t}\cdot 2^t\,=\,\infty,\]
which implies [2.iii].
\end{proof}

\section{An illustrative example}\label{sec-example}

A natural approach to studying one-sidedly unbounded Blackwell games is to approximate the payoff function from below by a sequence of bounded payoff functions.
For instance,
for each $n \in \N$, let $u_n = \min\{u,n\}$
and let $G_n = (A,B,u_n)$. 
One may expect that the values of the games $(G_n)_{n \in \N}$
converge to the value of $G$ as $n\to\infty$.
The following example shows, however, that this need not be the case.
In this example, the unbounded Blackwell game $G$ has value equal to~$1$, but in any bounded approximation from below, the value is at most $0$. 

\begin{example}[\textbf{The value of one-sidedly unbounded Blackwell games cannot be approximated by the values of bounded Blackwell games}]\label{ex-noapprox}\rm 
Consider the following one-sidedly unbounded Blackwell game $G=(A,B,u)$.
Each player has two actions $A=B=\{1,2\}$. The payoff is as follows: 
The actions at stage 0 are ignored. If, after stage 0,
player 2 only plays action 1, then the payoff is 1. 
If, 
after stage 0,
she plays action 2 for the first time
at stage $t\in\N^+$, then the payoff is determined by the actions in the next $t$ stages: if $a_{k}=b_{k}$ for every stage $k\in\{t+1,\ldots,2t\}$,
then the payoff is $2^{t}$;
and if $a_{k}\neq b_{k}$ for some stage $k\in\{t+1,\ldots,2t\}$,
then the payoff is 0. This game has the following features.\medskip\\
\noindent \textbf{Claim 1:} The value of the game $G$ is $v=1$.\smallskip\\
\textbf{Proof of Claim 1:} If player 2 never plays action 2 
after stage 0,
then the payoff is 1. Hence, it is enough to show that if player 2 
plays
action~2 for the first time at any stage $t\in \N^+$, then the continuation game has value 1. 
In the continuation game, it is optimal for each player to play both actions with probability $\frac{1}{2}$ in all stages $t+1,\ldots,2t$. This yields payoff $2^{t}$ with probability $\frac{1}{2^t}$ and payoff 0 with probability $1-\frac{1}{2^t}$, which in expectation gives payoff $1$, as desired. \medskip

\noindent \textbf{Claim 2:} Let $u':\mR\to\R$ be a bounded Borel-measurable payoff function\footnote{A typical example would be the payoff function $u'(r)\,=\,\min\{u(r),n\}$
for every $r \in \mR$, for some $n\in\N$.} such that $u'\leq u$. Consider the Blackwell game $G'=(A,B,u')$. The value $v'$ of $G'$ is 
non-positive.
\smallskip

\noindent\textbf{Proof of Claim 2:} Consider the game $G'$. Let $K\in\R$ be an upper bound of $u'$. Suppose that player 2 plays action 2 at stage~$t\in\N^+$ for the first time,
and
plays both actions with probability $\frac{1}{2}$ in all stages $t+1,\ldots,2t$.
Regardless of the actions of player~1 in these stages, the following happens: with probability $\frac{1}{2^t}$ the payoff under $u'$ is at most $K$ (as $K$ is an upper bound of $u'$), and with probability $1-\frac{1}{2^t}$ the payoff under $u'$ is at most 0 (as $u'\leq u$). That is, the expected payoff is at most $\frac{1}{2^t}\cdot K$. Since for large $t$ this expected payoff is arbitrarily close to 0, we have $v'\leq 0$. $\blacklozenge$
\end{example}

As Example \ref{ex-noapprox} illustrates, generally it is not possible to approximate one-sidedly unbounded Blackwell games by bounded ones  from below, not even in the case when the unbounded Blackwell game has a finite value. 
To prove that one-sidedly unbounded Blackwell games are determined, we will instead adapt the proof method of Martin [1998] and Maitra and Sudderth [1998] to one-sidedly unbounded Blackwell games.
As mentioned in the Introduction,
this adaptation poses several challenges.

\section{Main results}\label{sec-mainresults}

The following theorem extends the determinacy result of Martin [1998] (cf.~Theorem \ref{theorem-martin}) to one-sidedly unbounded payoff functions.

\begin{theorem}[\textbf{Determinacy of one-sidedly unbounded Blackwell games}]\label{theorem-unbdet}
Each one-sidedly unbounded Blackwell game is determined. 
Moreover, if the value is infinity, then player 1 (and trivially, player 2) has a 0-optimal strategy.
\end{theorem}

The proof is provided in Section \ref{sec-extendMartin}. 

In two-sidedly unbounded Blackwell games, it turns out that there always exists a strategy profile under which the expected payoff is not well defined.\footnote{Perhaps similar results exist in the literature for some models of dynamic games. We are however not aware of any.} Consequently, the definition of the value (cf.~Definition \ref{def-valdet}) does not extend to such games, and any alternative definition of the value would require substantial departure from the classical definition.

\begin{theorem}[\textbf{In two-sidedly unbounded Blackwell games, no well-defined expected payoff}]\label{theorem-noexp}
Let $G=(A,B,u)$ be a two-sidedly unbounded Blackwell game. Let $u^+:\mR\to\R$ be defined as $u^+(r)=\max\{u(r),0\}$ for all $r\in\mR$, and let $u^-:\mR\to\R$ be defined as $u^-(r)=\min\{u(r),0\}$ for all $r\in\mR$. Then, there is a strategy profile $(\sigma,\tau)$ such that $\E_{\sigma,\tau}[u^+]=\infty$ and $\E_{\sigma,\tau}[u^-]=-\infty$.
\end{theorem}

The proof of Theorem \ref{theorem-noexp} is provided in Section \ref{sec-prnoexp}.

We end
this section by considering an extension of the model of one-sidedly unbounded Blackwell games, by allowing the payoff function to take the value infinity. 
As mentioned in the Introduction,
in various
models in game theory and in verification theory, payoff infinity is an essential part of the model.

Let  $G=(A,B,u)$ be a Blackwell game such that $u:\mR\to[\underline M,\infty]$. The expected payoff $\E_{\sigma,\tau}[u]$ is well defined under any strategy profile $(\sigma,\tau)$, using the usual convention in measure theory that $0\cdot \infty=0$. 

The following theorem is an extension of Theorem~\ref{theorem-unbdet}.

\begin{theorem}[\textbf{Determinacy of one-sidedly unbounded Blackwell games with payoff infinity}]\label{theorem-payoffinf}
The statements of Theorem~\ref{theorem-unbdet} remain valid for all Blackwell games $G=(A,B,u)$ with a payoff function $u:\mR\to[\underline M,\infty]$, where $\underline M\in\R$. 
\end{theorem}

The proof of Theorem~\ref{theorem-payoffinf} is given in Section \ref{sec-prpayoffinf}. It follows the proof of Theorem~\ref{theorem-unbdet} with a minor adjustment.

\section{Applications}\label{sec-app}

In this section, we apply our results to multiplayer repeated games
and to win-lose
Blackwell games.

\subsection{$\ep$-Equilibrium in multiplayer repeated games with one-sidedly unbounded and tail-measurable payoffs}\label{sec-repgames}

In this section, we apply Theorem \ref{theorem-unbdet} to multiplayer repeated games with general payoffs, which are multiplayer extensions of Blackwell games. 

\begin{definition}[\textbf{Multiplayer repeated game with general payoffs}]\label{def-repgame} A \emph{multiplayer repeated game with general payoffs} is a tuple $G=(I,\{A_i:i\in I\},\{u_i:i\in I\})$ where:
\begin{itemize}
    \item $I$ is a nonempty finite set of players.
    \item $A_i$ is a nonempty finite action set for each player $i\in I$.\smallskip\\
    We denote by $\vec A=\prod_{i\in I}A_i$ the set of action profiles. We endow $A_i$ and $\vec A$ with their natural discrete topologies, and $\vec A^\N$ with the product-topology.
    \item $u_i:\vec A^\N\to\R$ is a Borel-measurable payoff function for each player $i\in I$.
\end{itemize} 
\end{definition}

The game is played similarly to a Blackwell game in Section \ref{sec-model}. 
At each stage $t\in\N$, each player $i\in I$ selects an  action $a_{t,i}\in A_i$, simultaneously with the other players. This induces an action profile $a_t=(a_{t,i})_{i\in I}\in \vec A$ at each stage $t$, and a run $(a_0,a_1,\ldots)\in \vec A^\N$. The resulting payoff for each player $i\in I$ is $u_i(a_0,a_1,\ldots)$. 
Strategies are defined analogously to those in Section \ref{sec-model}. 
We assume that each player maximizes her own payoff.

\begin{definition}[\textbf{$\ep$-equilibrium}] Consider a multiplayer repeated game as in Definition \ref{def-repgame}. Assume\footnote{This assumption is needed to ensure that the expected payoffs are well defined; cf.~Theorem~\ref{theorem-noexp}.} that, for each player $i\in I$, the payoff function $u_i$ is bounded or one-sidedly unbounded (below or above).
A strategy profile $\vec \sigma=(\sigma_i)_{i\in I}$ is an \emph{$\ep$-equilibrium}, where $\ep\geq 0$, if no player can gain more than $\ep$ by unilaterally deviating from her own strategy: 
\[\E_{\vec \sigma}[u_i]\,\geq\,\E_{\vec \sigma_{-i},\sigma'_i}[u_i]-\ep\hspace{0.6cm}\forall i\in I,
\forall \sigma'_i,\]
where $\vec \sigma_{-i}=(\sigma_j)_{j\neq i}$ is the strategy profile of the players other than $i$.
\end{definition}

A payoff function $u_i:\vec A^\N\to\R$ is called \emph{tail-measurable}, if $u_i(r)=u_i(r')$ 
for all runs  $r=(a_0,a_1,\dots)\in \vec A^\N$
and $r'=(a'_0,a'_1,\dots)\in \vec A^\N$ that satisfy $a_t = a'_t$ for every stage $t$ sufficiently large. In other words, $u_i$ is tail-measurable if $u_i(r)$ is not affected by changing finitely many coordinates in the run $r$. Various important evaluations in game theory and in the computer science literature are tail-measurable; 
for instance, the long-run average of stage-payoffs or the B\"{u}chi winning condition.
For an overview, we refer to Ashkenazi-Golan, Flesch, Predtetchinski and Solan [2022]. 

Ashkenazi-Golan, Flesch, Predtetchinski and Solan [2022] showed that every multiplayer repeated game with general payoffs admits an $\ep$-equilibrium, for every $\ep>0$, if all payoff functions are tail-measurable and bounded. The following theorem,
which is proved in Section \ref{sec-prpnas},
extends that result to one-sidedly unbounded payoffs. 

\begin{theorem}[\textbf{Existence of $\ep$-equilibrium in multiplayer repeated games with one-sidedly unbounded and tail-measurable payoffs}]\label{theorem-pnas}
Consider a multiplayer repeated game with general payoffs $G=(I,\{A_i:i\in I\},\{u_i:i\in I\})$ such that:
\begin{itemize}
    \item[{[C1]}] For each player $i\in I$, the payoff function $u_i$ is tail-measurable.
    \item[{[C2]}] For each player $i\in I$, the payoff function $u_i$ is bounded or one-sidedly unbounded
    (below or above). 
\end{itemize}
Then, for every $\ep>0$, the game $G$ admits an $\ep$-equilibrium. 
\end{theorem}

Note that Theorem~\ref{theorem-pnas} holds when for some players the payoff function is one-sidedly unbounded below, while for others it is one-sidedly unbounded above.

\subsection{Positive winning and almost surely winning strategies in win-lose Blackwell games}\label{sec-posalmwinning}

In this section, we apply Theorem \ref{theorem-payoffinf} to ``classical'' win-lose Blackwell games. A \emph{win-lose Blackwell game} is a Blackwell game as in Definition \ref{def-blgame}, where $u$ is the characteristic function of some Borel set $W \subseteq \mR$:
$u(r)=1$ if $r\in W$ and $u(r)=0$ if $r\in\mR\setminus W$. The set $W$ is called the 
\emph{winning set} of player 1, and the complement $\mR\setminus W$ is called the winning set of player 2. In such a game, the expected payoff under each strategy profile $(\sigma,\tau)$ is equal to $\E_{\sigma,\tau}[u]=\P_{\sigma,\tau}[W]$. A strategy~$\sigma$ of player 1 is called \emph{positive winning} if $\P_{\sigma,\tau}[W]>0$ for all strategies $\tau$ of player 2, and $\sigma$ is called \emph{almost surely winning} if $\P_{\sigma,\tau}[W]=1$ for all strategies $\tau$ of player 2. Positive winning strategies and almost surely winning strategies are defined similarly for player~2.

If the value exists and player 1 has no positive winning strategy,
then necessarily the value is $v=0$.
This implies that for every $\ep > 0$
there is a strategy $\tau$ such that $\prob_{\sigma,\tau}[W] < \ep$  for every strategy $\sigma$ of player 1. 
The existence of such strategies for every $\ep>0$ does not by itself \black imply that player 2 has an almost surely winning strategy $\tau$ such that $\prob_{\sigma,\tau}[W]=0$ for every $\sigma$.
Theorem \ref{cor-appwinningset} below shows that in fact in win-lose Blackwell games, a player has an almost-sure winning strategy if and only if the opponent has no positive winning strategy. 

\begin{theorem}[\textbf{Positive winning and almost surely winning strategies in win-lose Blackwell games}]\label{cor-appwinningset}
Consider a win-lose \black Blackwell game $G$ in which player 1's winning set is a Borel set $W\subseteq \mR$
(so player 2's winning set is $\mR\setminus W$). The following are equivalent:
\begin{itemize}
    \item[{[C1]}] Player 1 has no positive winning strategy: for every strategy $\sigma$ of player 1, there is a strategy $\tau$ of player 2 such that $\P_{\sigma,\tau}[W]=0$. 
    \item[{[C2]}] Player 2 has an almost surely winning strategy: there exists a strategy $\tau$ of player 2 such that $\P_{\sigma,\tau}[W]=0$ for all strategies $\sigma$ of player 1.
\end{itemize}
A similar equivalence holds with exchanged roles of the players.
\end{theorem}

Results similar to Theorem \ref{cor-appwinningset}
in related settings have been proven in the literature.
Chatterjee and Ibsen-Jensen [2015, Theorem 6] show the equivalence of [C1] and [C2] when the Blackwell game is endowed with a finite state space and the payoff is the long-run average of stage-rewards. Kiefer, Mayr, Shirmohammadi and Wojtczak [2017, Theorem 2] show the equivalence of [C1] and [C2] in turn-based games (the players move in turns) where the state and action spaces are countable. 
Our proof 
applies to a different
and in some respects more general setup and follows easily from Theorem \ref{theorem-payoffinf}; for the proof see Section \ref{sec-prappwinningset}, and for the extension to the model that allows a state space see Section \ref{sec-conc}.

Note that either Condition [C1] or [C2] implies that the value is $v=0$, but the converse is not true, as Example \ref{ex-winningprob} below shows. 

\begin{example}[\textbf{The value is $v=0$, but  Conditions [C1] and [C2] do not hold}]\label{ex-winningprob}\rm 
Consider the Blackwell game in which the action sets are $A=B=\{1,2\}$, and the winning set~$W$ of player 1 contains the following runs: 
(i) the run in which the action pair $(1,1)$ is 
always selected,
and
(ii) those runs in which the first action pair that differs from $(1,1)$ is $(2,2)$. The game can be represented by the following matrix, where $*$ indicates that, when the corresponding action pair is 
selected for the first time,
the 
outcome is fixed 
(it does not depend on the future actions):
 \begin{table}[H]
    \centering
    \setlength{\extrarowheight}{4pt}
    \begin{tabular}{c|c|c|}
       \multicolumn{1}{c}{} & \multicolumn{1}{c}{$b=1$}  & \multicolumn{1}{c}{$b=2$} \\\cline{2-3}
      $a=1$ & $1$ & $0^*$ \\\cline{2-3}
      $a=2$ & $0^*$ & $1^*$ \\\cline{2-3}
    \end{tabular}
    %\caption{\textit{Matrix} $M_1$}
\end{table} 

The value of the game is $v=0$. Indeed, for any $p\in(0,1)$, if player 2 always 
selects
action~1 with probability $1-p$ and action 2 with probability $p$, then regardless of the strategy of player~1, the expected payoff is at most $p$ (the unique best response for player 1 is to 
select
action~2 at stage 0).
Since $p$ can be as close to 0 as we wish, the value is indeed 0.

Condition [C1] does not hold in this game. Indeed, let $(p_t)_{t=0}^\infty$ be a sequence in $(0,1)$ such that $p^*:=\prod_{t=0}^\infty p_t>0$. Then, the strategy of player 1 that, at each stage $t$, plays action 1 with probability $p_t$ and action 2 with probability $1-p_t$ is positive winning. More precisely, if player 2 ever chooses action 2, say at stage $t$, then player 1 wins with probability $(1-p_t)\prod_{s=0}^{t-1}p_s \black >0$; whereas if player 2 never chooses action 2, then 
player 1 wins with probability $p^*>0$.

Condition [C2] does not hold either. 
Indeed, given a strategy $\tau$ of player 2,
let $\sigma$ be the strategy for player 1 that selects action 1 as long as $\tau$ selects action 1 with probability 1,
and selects action 2 otherwise.
If under $\tau$ player 2 always selects action 1 with probability 1, the payoff is 1.
And if under $\tau$,
at the first stage in which
\black
player 2 selects action 2 with positive probability,
she does so with probability $p$,
\black
then the payoff is $p$.
$\blacklozenge$
\end{example}

\section{Proofs}\label{sec-proofs}
\subsection{Pathwise-bounded submartingales}
The proof of Blackwell determinacy by Maitra and Sudderth [1998] for games with bounded payoff functions relies on a martingale convergence theorem. As an inspection of their proof reveals (see Section~\ref{sec-extendMartin}), if the payoff function in the game is not bounded above, then the martingale convergence theorem can no longer be used, as the relevant martingale fails to be bounded above. To address this difficulty we develop a weak version of the martingale convergence theorem suitable for our purposes. 

We consider a non-negative submartingale on a probability space adapted to a given filtration. Our key assumption is that the submartingale is pathwise-bounded in the sense that its every trajectory forms a bounded path. These assumptions do not guarantee that the submartingale converges almost surely. Nevertheless, we prove that the expectation of the limit superior of the process is at least as large as the expectation of the initial random variable. This fact is essential in our modification of the proof of determinacy.

Below we state the main result on pathwise-bounded submartingales and illustrate its tightness with the help of two examples. To complete the discussion of pathwise-bounded submartingales, at the end of the section we state a few additional findings. 

\begin{theorem}\label{theorem-unbsubmart-limsup} 
Suppose that $(Y_t)_{t\in\N}$ is a non-negative submartingale on a probability space $(\Omega,\cal{F},\P)$ adapted to a filtration $({\cal F}_t)_{t \in \N}$. Suppose furthermore that 
\begin{enumerate}
\item[{\rm[PB]}] the process is pathwise-bounded above: $S(\omega) := \sup_{t\in\N}Y_t(\omega)\,<\,\infty$ for each $\omega\in \Omega$, and
\item[{\rm[CC]}] the collection of upper level sets $\mathcal{C} := \bigl\{\{\omega \in \Omega:n \leq Y_{t}(\omega)\}: n,t \in \N\bigr\}$ is a compact class. 
\end{enumerate}
Then
$\E[Y_{0}] \leq \E[\limsup_{t \to \infty}Y_{t}]$. 
\end{theorem}

Notice that the conditions of the theorem imply that the variable $Y_{t}$ is bounded above for each $t \in \N$. However, they do not imply that the process is uniformly bounded or that it is uniformly integrable, as will be seen below.  

Before turning to the proof of the theorem, two remarks on the assumptions are in order. That pathwise-boundedness suffices for our purposes will become clear in the following subsection. The assumption that $\mathscr{C}$ is a compact class is also automatically fulfilled in our application in the proof of Theorem~\ref{theorem-unbdet}. More generally, it is satisfied if $\Omega$ is a compact topological space and $Y_{t} : \Omega \to \mathbb{R}$ is an upper semi-continuous function for each $t \in \N$.

The proof of the theorem is by contradiction. The argument rests on two observations about non-negative submartingales, stated as lemmata \ref{lemma--unbsubmart-limsup-step1} and \ref{lemma--unbsubmart-limsup-step2} below; these two statements impose neither the assumption of pathwise-boundedness [PB], nor that of the compact class [CC]. Roughly speaking, the lemmata show that the property $\E[\limsup_{t \to \infty}Y_{t}] < \E[Y_{0}]$ propagates to subsets of the state space $\Omega$ where the submartingale takes arbitrarily high values. Lemmata \ref{lemma--unbsubmart-limsup-step1} and \ref{lemma--unbsubmart-limsup-step2} established, we complete the proof of Theorem \ref{theorem-unbsubmart-limsup} by invoking assumptions [PB] and [CC] and obtaining a contradiction.    

\begin{lemma}\label{lemma--unbsubmart-limsup-step1}
Suppose that $(Y_t)_{t=0}^\infty$ is a non-negative submartingale on a probability space $(\Omega,\cal{F},\P)$ adapted to a filtration $({\cal F}_t)_{t \in \N}$. Let $L = \limsup_{t \to \infty}Y_{t}$. Suppose that $\E[L] < \E[Y_{0}]$. Then for each $r \in \N$ there is a stage $t \in \N$ and a set $A \in \mathcal{F}_{t}$ such that (a) $r \leq Y_{t}(\omega)$ for each $\omega \in A$ and (b) $\E[1_{A}L] < \E[1_{A}Y_{t}]$.
\end{lemma}

\begin{proof}
Fix an $r \in \N$ and suppose there is no set with the desired property. For $t \in \N$ define $A_{t} = \{Y_{0}<r,\ldots,Y_{t-1} < r, Y_{t}\geq r\}$,  $B_{t} = \{Y_{0}<r,\ldots,Y_{t} < r\}$, and $B = \bigcap_{t \in \N}B_{t}$. For $k \in \N$ define the stopping time $\tau_{k}(\omega) = \min\bigl(\{k\}\cup\{t\in\N:\omega\in A_t\}\bigr)$. For each $k \in \N$ we have
\[\E[Y_{0}] \leq \E[Y_{\tau_{k}}] = \sum_{t \leq k}\E\bigl[1_{A_{t}}Y_{t}\bigr] + \E\bigl[1_{B_{k}}Y_{k}\bigr],\]
where the inequality holds by the optional stopping theorem since $\tau_k$ is bounded by $k$. Consequently we obtain the following chain of inequalities:
\begin{align}
\nonumber
\E[Y_{0}] &\leq \sum_{t \in \N}\E\bigl[1_{A_{t}}Y_{t}\bigr] + \limsup_{k \to \infty}\E\bigl[1_{B_{k}}Y_{k}\bigr]\\
\label{equ:2}
&\leq \sum_{t \in \N}\E\bigl[1_{A_{t}}Y_{t}\bigr] + \E\bigl[\limsup_{k \to \infty}(1_{B_{k}}Y_{k})\bigr]\\
\label{equ:3}
&\leq \sum_{t \in \N}\E\bigl[1_{A_{t}}L\bigr] + \E\bigl[\limsup_{k \to \infty}(1_{B_{k}}Y_{k})\bigr]\\
\label{equ:4}
&= \sum_{t \in \N}\E\bigl[1_{A_{t}}L\bigr] + \E\bigl[1_{B}L\bigr]\\
\nonumber
&= \E[L].
\end{align}
Eq.~\eqref{equ:2} holds by Fatou's lemma, as  the random variables $1_{B_{k}}Y_{k}$ are uniformly bounded above by the constant $r$. Eq.~\eqref{equ:3} holds because $A_{t}$ satisfies clause (a) above, and hence violates clause (b). 
Eq.~\eqref{equ:4} holds because $\limsup_{k \to \infty}1_{B_{k}}Y_{k}(\omega)$ is 0 for $\omega\notin B$ and it is $L$ for $\omega\in B$. We have thus obtained a contradiction. This concludes the proof of Lemma \ref{lemma--unbsubmart-limsup-step1}.
\end{proof}

\begin{lemma}\label{lemma--unbsubmart-limsup-step2}
Under the hypotheses of Lemma \ref{lemma--unbsubmart-limsup-step1} there exist a sequence of stages $t_{0}, t_{1}, \ldots$ and a decreasing sequence of nonempty sets  $E_{0} \supseteq E_{1} \supseteq \cdots$ such that $E_{r} \in \mathscr{F}_{t_{r}}$ and $r \leq Y_{t_{r}}(\omega)$ for each $r \in \N$ and each $\omega \in E_{r}$.
\end{lemma}
\begin{proof}
Consider a pair $(t, A)$ where $t \in \N$ and $A \in \mathscr{F}_{t}$. We say that $(t,A)$ is \textit{good} if $\E[1_{A}Y_{t}] \leq \E[1_{A}L]$, and that $(t,A)$ is \textit{bad} otherwise. By the hypothesis, $(0,\Omega)$ is bad. Notice that if $(t,A)$ is bad, then the set $A$ necessarily has a positive measure since otherwise $\E[1_{A}L] = \E[1_{A}Y_{t}] = 0$. 

For $r=0$, let $(t_{0},E_{0}) = (0,\Omega)$. Suppose by induction that we have defined a bad pair $(t_{r},E_{r})$. The process $(1_{E_{r}}Y_{k+t_{r}})_{k = 0}^\infty$ satisfies the hypotheses of Lemma \ref{lemma--unbsubmart-limsup-step1}. The lemma thus gives a time $t_{r+1} \geq t_r$ and a set $E_{r+1} \in \mathscr{F}_{t_{r+1}}$ such that (a) the value $1_{E_{r}}Y_{t_{r+1}}$ is at least $r+1$ everywhere on $E_{r+1}$, and (b) $\E[1_{E_{r} \cap E_{r+1}}L] < \E[1_{E_{r} \cap E_{r+1}}Y_{t_{r+1}}]$. Property (a) implies the inclusion $E_{r} \supseteq E_{r+1}$ and property (b) implies that the pair $(t_{r+1},E_{r+1})$ is bad. 

This concludes the proof of Lemma \ref{lemma--unbsubmart-limsup-step2}. \end{proof}

\noindent\textbf{Proof of Theorem \ref{theorem-unbsubmart-limsup}:} To complete the proof of the theorem, consider the sequences $t_{r}$ and $E_{r}$ as in Lemma \ref{lemma--unbsubmart-limsup-step2}. Consider the upper level sets  $C_{r} = \{\omega \in \Omega: r \leq Y_{t_{r}}(\omega)\}$. For each $r \in \N$ the intersection $C_{0} \cap \cdots \cap C_{r}$ contains the set $E_{r}$ and it is therefore nonempty. Since the collection of upper-level sets is a compact class, the total intersection $\bigcap_{r \in \N}C_{r}$ is not empty. This contradicts pathwise-boundedness of the process. $\blacksquare$\medskip\\

Example \ref{example:counter} below illustrates that almost sure convergence is not guaranteed under the assumptions of Theorem \ref{theorem-unbsubmart-limsup}. 

\begin{example}\label{example:counter}\rm
Let $\Omega = \{0,1\}^{\N}$ be the Cantor space, $\mathscr{F}$ be its Borel sigma-algebra, and $\{\mathscr{F}_{t}\}_{t \in \N}$ be the natural filtration generated by the cylinder sets. For every $h \in \{0,1\}^{t}$, denote by $[h]$ the cylinder generated by $h$. Let $\{\epsilon_{t}\}_{t \in \N}$ be any sequence in $(0,1)$ with $\prod_{t \in \N}(1-\epsilon_{t}) > 0$. Define the measure $\P$ recursively on cylinders by setting $\P\bigl[[\oslash]\bigr] = 1$ and 
\[\frac{\P\bigl[[h\omega_{t}]\bigr]}{\P\bigl[[h]\bigr]} = \begin{cases} 1-\epsilon_{t},&\text{ if }\omega_{t} = 0,\\
\epsilon_{t},&\text{ if }\omega_{t} = 1,
\end{cases}\]
where $h \in \{0,1\}^{t}$ is a sequence of length $t \in \N$ and $\omega_{t}$ is the $t$'th coordinate function on $\Omega$. The measure $\P$ renders the coordinate functions $\omega_{0},\omega_{1},\ldots$ independent, with $\omega_{t}$ Bernoulli with parameter $\epsilon_{t}$.

The submartingale is defined recursively by $Y_{0} = 1$ and 
\[Y_{t+1}(\omega) = \begin{cases} 
1, &\text{ if }Y_{t}(\omega) = 0,\\ 
0, &\text{ if }Y_{t}(\omega) = 1\text{ and }\omega_{t} = 0,\\
\tfrac{1}{\epsilon_{t}}, &\text{ if }Y_{t}(\omega) = 1\text{ and }\omega_{t} = 1,\\
Y_{t}(\omega), & \text{ if }Y_{t}(\omega) > 1.
\end{cases}\]
In words, the rules of the process are: the value 0 is always followed by 1; from 1, the process either goes back to 0, or shoots above 1. Once the value of the process is greater than 1, it remains frozen at that level. 

The function $Y_{t}$ is measurable with respect to $\mathscr{F}_{t}$. To verify the submartingale inequality, we only have to worry about the case $Y_{t} = 1$. And in this case
\[\E[Y_{t+1}|\mathscr{F}_{t},Y_{t} = 1] = 0 \cdot (1-\epsilon_{t}) + \tfrac{1}{\epsilon_{t}} \cdot \epsilon_{t} = 1 = Y_{t}.\]

Note that the two crucial assumptions of Theorem \ref{theorem-unbsubmart-limsup} are met. In particular, [CC] is satisfied since the collection of cylinder sets $\bigcup_{t \in \N}{\cal F}_t$ is a compact class, and since $\mathscr{C}$ is its subset. 

Nonetheless, the submartingale does not converge almost surely. Indeed, the probability that the process oscillates between 1 and 0 is 
\[\P\bigl[\{Y_{0} = 1, Y_{1} = 0, Y_{2} = 1, Y_{3} = 0,\ldots\}\bigr] = \P\bigl[\{\omega\in\Omega:\omega_{2t} = 0\text{ for each }t \in \N\}\bigr] = \prod_{t \in \N}(1-\epsilon_{2t}) > 0.\ \hfill \blacklozenge\]
\end{example}

Example \ref{example-pathbound} illustrates that the assumption of pathwise-boundedness is crucial.
\begin{example}\label{example-pathbound}\rm
Consider the random walk on $\N$ such that state 0 is absorbing, and from each state $n\geq 1$ the process continues with probability $\frac{1}{2}$ in state $n-1$ and with probability $\frac{1}{2}$ in state $n+1$. The initial state is state 1. This random walk is a non-negative martingale.
Formally,
let $\Omega$, the sigma-algebra $\mathscr{F}$, and the filtration $({\cal F}_t)_{t \in \N}$ be as in Example \ref{example:counter}, and let $\P$ be the product probability measure under
which the coordinate functions are independent
Bernoulli random variables with parameter $\frac12$. \black Then the process $(Y_{t})_{t \in \N}$ is described recursively by $Y_{0}(\omega) = 1$ and 
\[Y_{t+1}(\omega) = \begin{cases}
0, &\text{if }Y_{t}(\omega) = 0,\\
Y_{t}(\omega) - 1, &\text{if }Y_{t}(\omega) > 0\text{ and }\omega_{t} = 0,\\
Y_{t}(\omega) + 1, &\text{if }Y_{t}(\omega) > 0\text{ and }\omega_{t} = 1.
\end{cases}\]
Assumption [CC] of Theorem \ref{theorem-unbsubmart-limsup} is satisfied, while [PB] is not: indeed, for $\omega = (1,1,1,\ldots)$, the sequence $Y_{t}(\omega)$ converges to infinity. The random walk absorbs in state 0 with probability 1 and hence $\limsup_{t \to \infty}Y_{t} = 0$ with probability 1. Hence $\E[\limsup_{t \to \infty}Y_{t}]=0<1=\E[Y_0]$, violating the conclusion of Theorem~\ref{theorem-unbsubmart-limsup}. $\blacklozenge$
\end{example}

We briefly discuss a few additional facts on pathwise-bounded submartingales. 

One can show under the assumptions of Theorem \ref{theorem-unbsubmart-limsup} that the expectation of the limit superior of the process equals the expectation of the limit inferior. If, moreover, the expectation of the limit superior is finite, then the process converges almost surely to a finite limit. A stronger conclusion holds when the process is a martingale: under assumptions [PB] and [CC], a non-negative martingale is uniformly integrable. Consequently, it converges almost surely and in \(L^1\) to a finite limit, whose expectation equals the expectation of the initial random variable.

\subsection{The proof of Theorem \ref{theorem-unbdet}}\label{sec-extendMartin}

The arguments below adapt the proof of 
Maitra and Sudderth [1998] of Blackwell determinacy in the case of bounded payoffs,
which itself is based on the seminal proof of Martin [1998].
Since the extension to games with one-sidedly unbounded payoffs requires subtle changes,
we provide a detailed proof.
\black

Let $G=(A,B,u)$ be a one-sidedly unbounded Blackwell game where $u:\mR\to [\underline M,\infty)$. Without loss of generality we take $\underline{M} = 0$. 

Denote by $\Phi=[0,\infty)^{A\times B}$ the set of functions $\phi:A\times B\to[0,\infty)$. For each $\phi\in\Phi$, let $\cal O(\phi)$ denote the one-shot game with action sets $A$ and $B$ and payoff function $\phi$, and let $\text{val}(\phi)$ denote the value of $\cal O(\phi)$:
\begin{equation}\label{eqn.oneshot:value}
\val(\phi)\,:=\,\max_{x\in\Delta(A)}\min_{y\in\Delta(B)} \sum_{(a,b)\in A\times B}x(a)\cdot y(b)\cdot \phi(a,b)\,=\,\min_{y\in\Delta(B)}\max_{x\in\Delta(A)}\sum_{(a,b)\in A\times B}x(a)\cdot y(b)\cdot \phi(a,b),
\end{equation}
which exists by the minmax theorem since $A$ and $B$ are finite.
\black

As in Martin [1998] and Maitra and Sudderth [1998], the heart of the proof is an auxiliary game of perfect information $\Gamma(w)$, played by artificial players I and II. 

Intuitively, player I's goal in the auxiliary game $\Gamma(w)$ is to prove that the value of the original Blackwell game $G$ is at least $w$. We think of $w$ as the initial ``target'' payoff for player I. In the course of the game, this target is updated, as follows. At each stage, player I proposes a matrix of continuation payoffs, one 
real number for
each action pair. Having observed this matrix, player II then chooses one specific action pair. The two moves together result in a new, updated ``target'' continuation payoff. Moves of player I are subject to the following constraint: the value of the matrix of continuation payoffs proposed by player I must be at least as great as the ``target'' continuation payoff as determined at the stage before.

We interpret the continuation payoffs as player I's promises, or bets. Player II's choice is interpreted as an invitation for player I to deliver on the promise, and satisfy the target continuation payoff. 
This way, players I and II generate a run of the Blackwell game and a sequence of target payoffs. Player I wins in the auxiliary game, if the limit superior of the target payoffs is smaller than or equal to the genuine payoff in the Blackwell game. In this case, the promises generated by player I are deemed ``justified''.

The analysis of the auxiliary game consists of two claims. The first claim shows that, if in $\Gamma(w)$ player I has a winning strategy, then the lower value of the original Blackwell game $G$ is at least $w$. If, instead, player II has a winning strategy in $\Gamma(w)$, 
then the upper value of the original Blackwell game $G$ is at most $w$.

We turn to the formal definition of the auxiliary game.\smallskip

\noindent\textbf{The auxiliary game $\Gamma(w)$.} The game $\Gamma(w)$ is played by two artificial players, player I and player II, where $w\in [0,\infty)$ is an initial parameter. The game $\Gamma(w)$ has perfect information, that is, the players choose actions in turns (and not simultaneously), and is played as follows. 
At stage 0 of $\Gamma(w)$:

\begin{itemize}
\item Player I chooses a function $\phi_0\in \Phi$ such that $\val(\phi_0)\geq w$. Each number $\phi_0(a,b)$ is interpreted as a promise by player I that if $(a,b)$ is 
selected,
then the payoff under $u$ will be at least $\phi_0(a,b)$.
\item Next, player II chooses an action pair $(a_0,b_0)\in A\times B$.
\end{itemize}
At a general stage $t\geq 1$ of $\Gamma(w)$:
\begin{itemize}
\item Player I chooses a function $\phi_t\in\Phi$ such that $\val(\phi_t)\geq \phi_{t-1}(a_{t-1},b_{t-1})$.
\item 
Next, player II chooses an action pair $(a_t,b_t)\in A\times B$.
\end{itemize}
Note that, in any stage $t\in\N$, player I has a legal action: she can choose the constant function $\phi_0 \equiv w$ at stage $0$ 
(i.e., the function $\phi_{0}(a,b) = w$ for each $(a,b) \in A \times B)$) and the constant function $\phi_t \equiv \phi_{t-1}(a_{t-1},b_{t-1})$ at each stage $t \geq 1$.  

A run $(\phi_0,a_0,b_0,\phi_1,a_1,b_1,\ldots)$ of the game $\Gamma(w)$ is declared to be winning for player I if the payoff under $u$ along the action pairs chosen by player II is at least the limit superior \black of the promises of player I:
\begin{equation}\label{eq-Iwins}
u(a_0,b_0,a_1,b_1,\ldots)\,\geq\, \limsup_{t\to\infty} \phi_t(a_t,b_t).
\end{equation}
Otherwise, the run is winning for player II.

Let $\overline{\mR}(w)=(\Phi\times A\times B)^\N$. Endow $\overline{\mR}(w)$ with the product topology, where $\Phi$, $A$, and $B$ each have the discrete topology (note that the infinite set $\Phi$ also has the discrete topology). Let $\mR(w)$ denote the set of runs in the game $\Gamma(w)$. Thus, $\mR(w)$ contains those elements $(\phi_0,a_0,b_0,\phi_1,a_1,b_1,\ldots)$ of $\overline{\mR}(w)$ where player I's actions are eligible: $\val(\phi_0)\geq w$ and $\val(\phi_t)\geq \phi_{t-1}(a_{t-1},b_{t-1})$ at each stage $t\geq 1$. Hence, $\mR(w)$ is a closed subset of $\overline{\mR}(w)$. Moreover, the set of those runs in $\mR(w)$ that are winning for player I is a Borel-measurable subset of $\mR(w)$ (and the same holds for player II's winning set).

The game $\Gamma(w)$ is played with pure strategies only, i.e.,  the players cannot randomize their actions.
Each pair of pure strategies in $\Gamma(w)$ induces a unique run in $\mR(w)$. A pure strategy $\sigma^{*}$ for player I is called \emph{winning} in $\Gamma(w)$ if, regardless of the strategy $\tau^{*}$ of player II, the run in $\mR(w)$ induced by $(\sigma^{*},\tau^{*})$ is winning for player I. A pure strategy $\tau^{*}$ for player II is called winning in $\Gamma(w)$ if, regardless of the strategy $\sigma^{*}$ of player I, the run in $\mR(w)$ induced by $(\sigma^{*},\tau^{*})$ is winning for player II. 

Since $\Gamma(w)$ is a perfect information game with Borel winning sets, by Martin [1975], either player I has a 
pure winning strategy in $\Gamma(w)$ or player II does. 
It follows from the definition of $\Gamma(w)$ that there is a unique $w^*\in [0,\infty]$ such that player I has a pure winning strategy in $\Gamma(w)$ for all $w\in [0,\infty)$ satisfying $w<w^*$, and player II has a pure winning strategy in $\Gamma(w)$ for all $w\in [0,\infty)$ satisfying $w>w^*$.   

We show the following two claims:
\begin{enumerate}[leftmargin=2cm,labelwidth=2cm]
    \item[Claim 1:] Let $w\in [0,\infty)$ be such that $w<w^*$. Then, in the game $G$, player 1 has a strategy~$\sigma$ such that $\E_{\sigma,\tau}[u]\geq w$ for all strategies $\tau$ of player 2. 
    \item[Claim 2:] Let $w\in [0,\infty)$ be such that $w>w^*$. Then, in the game $G$, player 2 has a strategy~$\tau$ such that $\E_{\sigma,\tau}[u]\leq w$ for all strategies $\sigma$ of player 1. 
\end{enumerate}
By Proposition \ref{prop-valuestr}, these two claims show that $w^*$ is the value of the original Blackwell game $G$.

\bigskip
\noindent\textbf{Proof of Claim 1.} Let $w \in [0,\infty)$ be such that $w<w^*$. As $w<w^*$, in the auxiliary game $\Gamma(w)$, player I has a pure winning strategy $\sigma^{*}$. 

We now define an element $\phi(h)$ of $\Phi$ at each history $h$ of the game $G$. This is done recursively on the length of $h$. At the empty history $h_0=\varnothing$ at stage 0, let $\phi(h_0)\in\Phi$ be the initial choice of $\sigma^{*}$ at stage 0: $\phi(h_0)=\black\phi(\varnothing)=\sigma^{*}(\varnothing)$. At a history $h_1=(a_0,b_0)$ at stage 1, let
\[\phi(h_1)\,=\,\sigma^{*}\big(\phi(h_0),a_0,b_0\big).\]
Generally, consider a history $h_t=(a_0,b_0,\ldots,a_{t-1},b_{t-1})$ at stage $t\geq 2$. Suppose that $\phi$ has been defined on all the initial segments $h_{k} = (a_0,b_0,\ldots,a_{k-1},b_{k-1})$, $0 \leq k < t$, of $h_{t}$. Define  
\[\phi(h_t)\,=\,\sigma^{*}\big(\phi(h_{0}),a_0,b_0,\phi(h_{1}),a_1,b_1,\ldots,\phi(h_{t-1}),a_{t-1},b_{t-1}\big).\]
The map $\phi : H \to \Phi$ thus defined is said to be \emph{induced} by $\sigma^{*}$. We fix $\phi$ to be that induced by $\sigma^{*}$ for the rest of the proof of Claim 1.

In the game $G$, let $\sigma$ be a strategy of player 1 such that, at each history $h$, the mixed action $\sigma(h)\in \Delta(A)$ is optimal in the one-shot game ${\cal O}(\phi(h))$. We argue that $\E_{\sigma,\tau}[u]\geq w$ for all strategies $\tau$ of player 2, as desired in Claim 1. Thus take an arbitrary strategy $\tau$ of player 2.

For each $t \in \N$ define the function $Y_{t} : \mathscr{R} \to [0,\infty)$ by 
\[Y_t (a_{0},b_{0},a_{1},b_{1},\ldots) \,=\,\phi(a_0,b_0,\ldots,a_{t-1},b_{t-1})(a_t,b_t).\]
Notice that
\begin{equation}
\label{equ:mart:0}
\E_{\sigma,\tau}[Y_{0}] = \E_{\sigma,\tau}[\phi(\varnothing)(a_{0},b_{0})] = \sum_{(a_{0},b_{0})\in A\times B}\sigma(\varnothing)(a_{0}) \cdot \tau(\varnothing)(b_{0}) \cdot \phi(\varnothing)(a_{0},b_{0}) \geq \val(\phi(\varnothing)) \geq w,
\end{equation}
where the first inequality holds as $\sigma(\varnothing)$ is an optimal mixed action for player 1 in the one-shot game ${\cal O}(\phi(\varnothing))$, and the second inequality holds since $\phi(\varnothing) = \sigma^{*}(\varnothing)$ is a legal first move of player I in the auxiliary game $\Gamma(w)$.

Let $\mathcal{F}$ be the Borel sigma-algebra on $\mathscr{R}$ and for each $t \in \N$ let $\mathcal{F}_{t}$ be the sigma-algebra on $\mathscr{R}$ generated by the cylinder sets $\{[h]:h \in H_{t+1}\}$. We argue that the process $(Y_t)_{t=0}^\infty$ is a submartingale on the measure space $(\mathscr{R}, \mathcal{F}, \P_{\sigma,\tau})$ relative to the filtration $\{\mathcal{F}_{t}\}_{t \in \N}$. Indeed, since $A$ and $B$ are finite sets, each variable $Y_{t}$ only takes finitely many values. To derive the submartingale inequality, consider a history $h_{t} = (a_0,b_0,\ldots,a_{t-1},b_{t-1}) \in H_{t}$ at stage $t \geq 1$ such that $\P_{\sigma,\tau}([h_t])>0$. \black We have:
\begin{align*}
\E_{\sigma,\tau}\bigl[Y_{t}|[h_{t}]\bigr] &= \E_{\sigma,\tau}[\phi(h_{t})(a_{t},b_{t})]\\&= \sum_{(a_{t},b_{t})\in A\times B}\sigma(h_{t})(a_{t}) \cdot \tau(h_{t})(b_{t}) \cdot \phi(h_{t})(a_{t},b_{t})\\ &\geq \val(\phi(h_{t})) \\&\geq \phi(h_{t-1})(a_{t-1},b_{t-1}) = Y_{t-1},
\end{align*}
where once again the first inequality holds as $\sigma(h_t)$ is an optimal mixed action for player~1 in the one-shot game $\mO(\phi(h_t))$,
and the second inequality holds 
since $\phi(h_t)$ is the valid move of player~I at stage $t$ in $\Gamma(w)$ prescribed by $\sigma^*$ at the corresponding history.\black

As player I's strategy $\sigma^{*}$ is winning in $\Gamma(w)$, in view of \Eqref{eq-Iwins} we have 
\begin{equation}\label{eq-lims}
\limsup_{t\to\infty}\;Y_t(r)
\,=\, \limsup_{t\to\infty}\;\phi(a_0,b_0,\ldots,a_{t-1},b_{t-1})(a_t,b_t)
\,\leq\,u(r)
\,<\,\infty\hspace{0.7cm}\forall r\in\mR,
\end{equation} and hence
\begin{equation}\label{eq-supbounded}
\sup_{t\in\N}Y_t(r)\,<\,\infty\hspace{0.7cm}\forall r\in\mR.
\end{equation}

We verify that the submartingale satisfies the conditions [PB] and [CC] of Theorem \ref{theorem-unbsubmart-limsup}. By \eqref{eq-supbounded}, the process $(Y_t)_{t=0}^\infty$ is pathwise-bounded, thus [PB] is satisfied. To verify [CC], note that since $A$ and $B$ are finite sets, the algebra $\cup_{t \in \N}\mathcal{F}_{t}$ is a compact class. For each $t \in \N$ the random variable $Y_{t}$ is $\mathcal{F}_{t}$-measurable. In particular, the upper level sets of $Y_{t}$ are contained in $\mathcal{F}_{t}$. Consequently, $\mathscr{C} \subseteq \cup_{t \in \N}\mathcal{F}_{t}$, establishing [CC].

By Theorem \ref{theorem-unbsubmart-limsup}, 
\[\E_{\sigma,\tau}[\limsup_{t \to \infty}Y_{t}]\,\geq\,\E_{\sigma,\tau}[Y_0].\]
Hence, by Eqs.~\eqref{eq-lims} and \eqref{equ:mart:0},
\[\E_{\sigma,\tau}[u]\,\geq\,\E_{\sigma,\tau}\big[\limsup_{t\to\infty}\,Y_t\big]\,\geq\,\E_{\sigma,\tau}[Y_0]\,\geq\,w.\]
The proof of Claim 1 is complete.\smallskip

\noindent\textbf{Proof of Claim 2.} 
It suffices to prove that for every $w > w^*$ and every $\delta>0$, player 2 has a strategy $\tau$ in the game $G$ such that $\E_{\sigma,\tau}[u]\leq w+\delta$ for all strategies $\sigma$ of player 1. \black

As $w>w^*$, in the auxiliary game $\Gamma(w)$, player II has a pure winning strategy $\tau^{*}$. We first define consistency (with respect to $\tau^{*}$ and $\delta$) of a history $h_{t} \in H$ of the Blackwell game $G$ and at the same time, for each history $h_{t} \in H$ at stage $t$ declared consistent, we define (a) an element $\psi(h_{t})$ of $\Phi$ if $t\geq 1$\black, and (b) a history $h_{t}^{*}$ in $\Gamma(w)$ at stage $t$ (consisting of $t$ \black pairs of moves of players I and II, and terminating with the move of player II at stage $t-1$). This will be done by recursion on the length of the history $h_{t}$.

Before proceeding with the formal development, we explain the essence of the construction intuitively. The exercise can be seen as an attempt at reconstructing moves of player I in the auxiliary game from the moves of player II produced using the winning strategy $\tau^{*}$. Take a length-1 history $h_{1} = (a_{0},b_{0})$. What moves $\phi_{0}$ of player I at stage 0 would player II respond to by choosing the action pair $(a_{0},b_{0})$? In the case that player II would not respond with $(a_{0},b_{0})$ to any legal move of player I, the history $h_{1} = (a_{0},b_{0})$ is declared inconsistent; otherwise, $h_{1}$ is called consistent. If $h_{1}$ is consistent, there may exist many legal moves of player I that lead player II to respond with $(a_{0},b_{0})$. To single out one specific move $\phi_{0}$ of player I, we adopt the most pessimistic perspective
from player II's point of view; namely, we select the payoff matrix $\phi_{0}$ that has the smallest continuation payoffs in each cell. The move of player I thus reconstructed will be denoted by $\psi(h_{1})$, and the history in $\Gamma(w)$ corresponding to $h_{1}$ will be defined by $h_{1}^{*} = (\psi(h_{1}),a_{0},b_{0})$. 

We turn to the recursive definitions.\smallskip

The empty sequence $h_{0} = \varnothing$ in $G$ is by definition consistent. Define the corresponding history in $\Gamma(w)$ to be the empty history $h_{0}^{*} = \varnothing$. 

Let $t \in \N$ and consider a history $h_{t} = (a_{0},b_{0},\ldots,a_{t-1},b_{t-1})$ of $G$. If $h_{t}$ is inconsistent, all its extensions $(h_{t},a_{t},b_{t})$ are declared inconsistent. Suppose that $h_{t}$ is consistent and that the corresponding history $h_{t}^{*}$ in $\Gamma(w)$ has been defined. An extension $h_{t+1} = (h_{t},a_{t},b_{t})$ of $h_{t}$ is declared consistent if there exists a legal move $\phi_{t} \in \Phi$ of player I at stage $t$ of the auxiliary game $\Gamma(w)$ such that 
\begin{equation}\label{eqn.consistency}
\tau^{*}(h_{t}^{*},\phi_{t}) = (a_{t},b_{t}).
\end{equation}
Let $\Phi(h_{t},a_{t},b_{t})$ denote the set of player I's legal moves $\phi_{t} \in \Phi$ at $h_{t}^{*}$ satisfying \eqref{eqn.consistency}.

\begin{comment}
A history $h_{1} = (a_{0},b_{0})$ at stage 1 is declared consistent if there exists a legal move $\phi_{0}$ of player I at stage 0 of the auxiliary game $\Gamma(w)$ such that 
\begin{equation}\label{eqn.consistency:at1}
\tau^{*}(\phi_{0}) = (a_{0},b_{0}).
\end{equation}

Let $t \in \N$. Consider a consistent history $h_{t} = (a_{0},b_{0},\ldots,a_{t-1},b_{t-1})$ at stage $t \geq 1$. Suppose either that $t = 1$, or that $t \geq 2$ and that $\psi$ has been defined on all the nonempty initial segments $h_{k} = (a_{0},b_{0},\ldots,a_{k-1},b_{k-1})$, $1 \leq k < t$, of $h_{t}$ in such a way that 
\[\psi(h_{1}),(a_0,b_0),\psi(h_{2}),(a_1,b_1),\ldots,\psi(h_{t-1}),(a_{t-2},b_{t-2})\]
is a legal ``partial run'' in the game $G(v)$ in which II uses $\tau$. Abbreviate the ``partial run'' above by $\alpha(p)$. (We define $\alpha$ at the empty sequence to be the empty sequence.)
\end{comment}

As before, let $h_{t} = (a_0,b_0,\dots,a_{t-1},b_{t-1})$ be a consistent history in $G$ of length $t \geq 0$, and let $h_t^*$ be the corresponding history in $\Gamma(w)$; For $t\geq 1$ it is given by \[h_t^*=(\psi(h_1),a_0,b_0,\ldots, \psi(h_t),a_{t-1},b_{t-1}).\]
%In the case $t \geq 1$, let $\psi(h_{t}) \in \Phi$ denote the last move of player I along the sequence $h_{t}^{*}$ (that is, player I's move at stage $t-1$). 

Define a function $\underline{\phi}(h_{t}) : A \times B \to [0,\infty]$ by letting
\[\underline{\phi}(h_{t})(a,b) = \displaystyle\inf_{\phi_{t} \in \Phi(h_{t},a,b)} \phi_{t}(a,b)\]
if the extension $(h_{t},a,b)$ of $h_{t}$ is consistent, and $\underline{\phi}(h_{t})(a,b) = \infty$ otherwise. 

As $\underline{\phi}(h_{t})$ can assign infinite payoff to some action profiles, it is not in general an element of $\Phi$, and not a legal move of player I. Nonetheless, we can treat it as a payoff matrix, and define the value of the corresponding one-shot game $\mathcal{O}(\underline{\phi}(h_{t}))$ by Equation \eqref{eqn.oneshot:value} (with sup replacing max); \black using the usual convention in measure
theory that $0\cdot\infty=0$. The minimax theorem continues to hold,
see, e.g., Theorem 2 in Flesch, Predtetchinski, and Sudderth [2020].
\black

\begin{lemma}\label{lemma-claim2u}
If $t = 0$, then $\val(\underline{\phi}(h_{0})) \leq w$. If $t \geq 1$, then $\val(\underline{\phi}(h_{t})) \leq \psi(h_{t})(a_{t-1},b_{t-1})$, where $(a_{t-1},b_{t-1})$ is the last action pair in $h_{t}$.
\end{lemma}
\begin{proof}
Let us write $w_{t}$ to denote either $w$ (if $t = 0$) or $\psi(h_{t})(a_{t-1},b_{t-1})$ (if $t \geq 1$). Towards obtaining a contradiction, assume that there is an $\varepsilon>0$ such that $w_{t} + \varepsilon < \val(\underline{\phi}(h_{t}))$. 

Define a function $\phi^{**} : A \times B \to [0,\infty]$ by $\phi^{**}(a,b) = \max\{\underline{\phi}(h_{t})(a,b)-\varepsilon,0\}$. Plainly, $w_{t} < \val(\phi^{**})$. Like the function $\underline{\phi}(h_{t})$, the function $\phi^{**}$ may take the value $\infty$ for some action pairs, and hence need not be a legal move with which player I can extend the history $h_{t}^{*}$. We approximate $\phi^{**}$ by a finite function $\phi^*$, an element of $\Phi$. 

For $m \in \mathbb{N}$ let $\phi^{m} \in \Phi$ be given by $\phi^{m}(a,b) = \min\{m,\phi^{**}(a,b)\}$ for each $(a,b) \in A \times B$. Then $\val(\phi^{m}) \uparrow \val(\phi^{**})$ as $m \uparrow \infty$; this is the truncation argument used in the proof of Theorem~2 in Flesch, Predtetchinski, and Sudderth [2020]. \color{black} Therefore, for a sufficiently large $m^{*} \in \mathbb{N}$, the function $\phi^{m^{*}}$ satisfies $w_{t} < \val(\phi^{m^{*}})$, and is therefore a legal move for player I at stage $t$ following the history $h_{t}^{*}$. Define $\phi^{*}$ to be $\phi^{m^{*}}$.

Let $(a^{*},b^{*}) = \tau^{*}(h_{t}^{*},\phi^{*})$. Thus $\phi^{*} \in \Phi(h_{t},a^{*},b^{*})$. In particular, the extension $(h_{t}, a^*,b^*)$ of $h_{t}$ is consistent and moreover $\underline{\phi}(h_t)(a^*,b^*) \leq\phi^*(a^*,b^*)<\infty$. \black We now derive a contradiction.

If $\phi^*(a^*,b^*)=0$, then $\tau^{*}$ is easily defeated if player \black I plays $\phi^*$ after $h_{t}^{*}$ and thereafter puts down the identically zero function on $A \times B$ at each of his subsequent turns to play, contradicting the fact that $\tau^{*}$ is a winning strategy of player II in $\Gamma(w)$. 

If $\phi^*(a^*,b^*)>0$, then $\phi^{*}(a^*,b^*) \leq \phi^{**}(a^*,b^*) = \underline{\phi}(h_{t})(a^*,b^*)-\varepsilon$, contradicting the definition of $\underline{\phi}(h_{t})$. This completes the proof of the lemma.
\end{proof}

Lemma \ref{lemma-claim2u} implies in particular that the value of the one-shot game $\mathcal{O}(\underline{\phi}(h_{t}))$ is finite. This means that player II has an action $b \in B$ such that the extension $(h_t,a,b)$ of $h_t$ is consistent for every $a \in A$. We call such an action \underline{consistent at} $h_{t}$. 

Let $h_{t+1} = (h_{t},a_{t},b_{t})$ be a consistent extension of $h_{t}$. Define $\psi(h_{t+1})$ to be an element of $\Phi(h_{t+1})$ such that 
\begin{equation}\label{eqn.claim2-psi}
\psi(h_{t+1})(a_{t},b_{t}) \le \underline{\phi}(h_{t})(a_{t},b_{t}) + \tfrac{\delta}{2^{t+1}}.
\end{equation}
Define 
\begin{equation}\label{eqn.claim2-h_t^*}
h_{t+1}^{*} = (h_{t}^{*}, \psi(h_{t+1}), a_{t}, b_{t}).
\end{equation}
As $\psi(h_{t+1})$ is chosen from the set $\Phi(h_{t+1})$, we have
\begin{equation}\label{eqn.claim2-betaplay}
\tau^{*}(h_{t}^{*}, \psi(h_{t+1})) = (a_{t}, b_{t})
\end{equation}
and
\begin{equation}\label{eqn.claim2-psi:legalmove}
\psi(h_{t})(a_{t-1},b_{t-1}) \leq \val(\psi(h_{t+1})),
\end{equation}
where $(a_{t-1},b_{t-1})$ denotes the last action pair (at stage $t-1$) of $h_{t}$. 
This completes the recursive definition.
We are now ready to define the strategy $\tau$ for player~2 in $G$.\smallskip

For a consistent history $h_{t}$ in $G$ of length $t$, 
define $\tau(h_{t})$ to be any optimal mixed action for player 2
in the one-shot game $\mathcal{O}(\underline{\phi}(h_{t}))$. Recall the definition of a consistent action above and let $B(h_{t}) \subseteq B$ be the set of player 2's actions consistent at $h_{t}$. 
By Lemma \ref{lemma-claim2u} the value $\val(\underline{\phi}(h_{t}))$ of $\mathcal{O}(\underline{\phi}(h_{t}))$ is finite, 
and hence the strategy $\tau(h_{t})$ is supported on $B(h_{t})$. For an inconsistent history $h_{t}$, $\tau(h_{t})$ can be taken to be any mixed action on $B$.

Let $\sigma$ be any strategy for player~1 in $G$. %Abbreviate $P_{\sigma,\tau}$ by $P$ and $E_{\sigma,\tau}$ by $E$.
Call a run $r = (a_{0},b_{0},a_{1},b_{1},\ldots)$ in $G$ \textit{strongly consistent} if $b_{t} \in B(h_{t})$ for each $t \in \mathbb{N}$.
Any prefix of a strongly consistent run $r$ is consistent. Let $\mathscr{C} \subseteq \mathscr{R}$ denote the set of all strongly consistent runs. 
By the choice of $\tau$, the measure $\P_{\sigma,\tau}$ is supported on $\mathscr{C}$.

\begin{lemma}\label{lemma-claim2:super}
$\E_{\sigma,\tau}[u] \leq w+\delta$.
\end{lemma}
\begin{proof}
For $t \in \N$ define $W_{t} : \mathscr{C} \to [0,\infty)$ by letting $W_{0} \equiv \delta + w$ and, for $t \in \N$, 
\[W_{t+1}(a_{0},b_{0},a_{1},b_{1},\ldots) = \tfrac{\delta}{2^{t+1}} + \psi(a_{0},b_{0},\ldots,a_{t},b_{t})(a_{t},b_{t}).\]

The process $(W_{t})_{t \in \N}$ is a $\P_{\sigma,\tau}$-supermartingale on $\mathscr{C}$ with respect to the natural filtration. 
Indeed, for every history $h_{t}$ of length $t \geq 1$ having a positive $\P_{\sigma,\tau}$-probability, 
\begin{align}
%E(Z_{t+1}|[h_{t}]) \leq Z_{t} + \tfrac{\delta}{2^{t+1}}\\ 
\nonumber
\E_{\sigma,\tau}\bigl[W_{t+1}|[h_{t}]\bigr] &= \tfrac{\delta}{2^{t+1}} + \sum_{a_{t} \in A} \sum_{b_{t} \in B(h_{t})} \psi(h_{t},a_{t},b_{t})(a_{t},b_{t}) \cdot \sigma(h_{t})(a_{t}) \cdot \tau(h_{t})(b_{t})\\
\label{equ:mart:1a}
&\leq \tfrac{\delta}{2^{t+1}} + \tfrac{\delta}{2^{t+1}} + \sum_{a_{t} \in A} \sum_{b_{t} \in B(h_{t})} \underline{\phi}(h_{t})(a_{t},b_{t}) \cdot \sigma(h_{t})(a_{t}) \cdot \tau(h_{t})(b_{t})\\
\label{equ:mart:1b}
&\leq \tfrac{\delta}{2^{t}} + \val(\underline{\phi}(h_{t}))\\[3pt]
\label{equ:mart:1c}
&\leq \tfrac{\delta}{2^{t}} + \psi(h_{t})(a_{t-1},b_{t-1}) = W_{t},
\end{align}
where \eqref{equ:mart:1a} holds by \eqref{eqn.claim2-psi}, \eqref{equ:mart:1b} holds since  $\tau(h_{t})$ is an optimal mixed action for player 2 in the one-shot game $\mathcal{O}(\underline{\phi}(h_{t}))$, and \eqref{equ:mart:1c} holds by Lemma \ref{lemma-claim2u}. We likewise obtain $\E_{\sigma,\tau}\bigl[W_{1}|[h_{0}]\bigr] \leq W_{0}$ by replacing $\psi(h_{t})(a_{t-1},b_{t-1})$ in \eqref{equ:mart:1c} by $w$. 

Being a non-negative $\P_{\sigma,\tau}$-supermartingale, the process $(W_{t})_{t \in \N}$ converges pointwise $\P_{\sigma,\tau}$-almost surely. 
Using Fatou's Lemma and the supermartingale property,  
\[\E_{\sigma,\tau}[\limsup_{t\to \infty} W_t] \,=\, \E_{\sigma,\tau}[\liminf_{t\to \infty} W_t] \,\leq\, \liminf_{t\to \infty}\, \E_{\sigma,\tau}[W_t] \,\leq\, \E_{\sigma,\tau}[W_0]\,=\, \delta + w.\]

Finally, consider a strongly consistent run $r = (a_{0},b_{0},a_{1},b_{1},\ldots)$ in $G$ and let $h_{0},h_{1},\ldots,$ be its initial segments. Consider the corresponding run $r^{*} = (\psi(h_{1}),a_{0},b_{0},\psi(h_{2}),a_{1},b_{1},\ldots)$ in $\Gamma(w)$. By virtue of the recursive definition (see \Eqref{eqn.claim2-betaplay}), the action pairs $(a_{t},b_{t})$ at each stage are all produced by applying the strategy $\tau^{*}$ at each stage of the auxiliary game. Since $\tau^{*}$ is player II's winning strategy in the auxiliary game, the run $r^{*}$ is won by player II. Hence:
\[u(r) \,\leq\, \limsup_{t\to \infty\black}\psi(h_{t+1})(a_{t},b_{t}) \,=\,  \limsup_{t\to \infty\black}W_{t}(r).\]
As the measure $\P_{\sigma,\tau}$ is supported on the set of strongly consistent runs, we have \[\E_{\sigma,\tau}[u] \leq \E_{\sigma,\tau}[\limsup_{t \to \infty}W_{t}] \leq \delta + w.\]
\end{proof}

\subsection{Illustrations and discussion about the proof of Theorem \ref{theorem-unbdet}}\label{sec-discussion}
The examples below illustrate the proof of Theorem \ref{theorem-unbdet}. They are followed by a discussion highlighting differences with the original proof of the determinacy in the bounded case by Maitra and Sudderth [1998].

\begin{example}[\textbf{Illustration of the proof by revisiting Example \ref{ex-noapprox}}]\rm  
Consider again the one-sidedly unbounded Blackwell game $G=(A,B,u)$ in Example \ref{ex-noapprox}. Recall that the value of $G$ is $v=1$. 
We will now illustrate the proof of Claim 1 above. 

Let\footnote{In this example, player I has a winning strategy in the game $\Gamma(w)$ even when $w=1$.} $w<1=v$, 
player I has a winning strategy in the auxiliary game $\Gamma(w)$. We define a 
pure
strategy $\sigma^{*}$ for player I below; it will follow from the construction that $\sigma^{*}$ is winning in $\Gamma(w)$. 

Define $\sigma^{*}$ by considering three cases:
\begin{itemize}
\item[{[1]}] Assume that the game $\Gamma(w)$ is in some stage $t$, and 
that, except possibly at stage 0,
player II has only chosen the action pairs $(1,1)$ and $(2,1)$ in all past stages (corresponding to a history in the original game~$G$ in which player 2 has only played action 1). 
Let $\sigma^{*}$ choose\footnote{One could also choose $\phi\equiv w$; there are many possible choices for $\phi$.} $\phi\equiv 1$ (i.e., $\phi(a,b)=1$ for all $(a,b)\in A\times B$).
\item[{[2]}] Assume that player II chose one of the action pairs $(1,2)$ or $(2,2)$ (corresponding to a history in the original game $G$ in which player 2 played action 2), which happened 
at stage $t\in\N^+$ for the first time, and that the current stage is $k\in\{t+1,\ldots,2t\}$. We have two subcases.
\begin{itemize}
    \item[{[2.1]}] If player II chose either of the action pairs $(1,2)$ and $(2,1)$ in at least one of the stages $t+1,\ldots,k-1$ (corresponding to a history in the original game $G$ where, regardless of the continuation, the payoff by $u$ is going to be 0), then let $\sigma^{*}$ choose $\phi\equiv 0$.
    \item[{[2.2]}] If player II only chose either the action pair $(1,1)$ or the action pair $(2,2)$ in every stage $t+1,\ldots,k-1$ (corresponding to a history in the original game $G$ where, depending on the continuation, the payoff by $u$ can still be $2^t$ or 0), then let $\sigma^{*}$ choose $\phi$ according to the following table:
    \begin{table}[H]
    \centering
    \setlength{\extrarowheight}{4pt}
    \begin{tabular}{c|c|c|}
       \multicolumn{1}{c}{} & \multicolumn{1}{c}{$b=1$}  & \multicolumn{1}{c}{$b=2$} \\\cline{2-3}
      $a=1$ & $2^{k-t}$ & 0 \\\cline{2-3}
      $a=2$ & 0 & $2^{k-t}$ \\\cline{2-3}
    \end{tabular}
    %\caption{\textit{Matrix} $M_1$}
\end{table}  
Thus, at stage $t+1$ the values of $\phi$ are 2 and 0, and at stage $2t$ they are $2^t$ and 0.
\end{itemize}
\item[{[3]}] Suppose that player II chose one of the action pairs $(1,2)$ or $(2,2)$, which happened 
at stage $t\in\N^+$ for the first time, and the current stage is $k\geq 2t+1$. Now the action choices $(a_0,b_0,\ldots,a_{2t},b_{2t})$ of player II (which is a history in the original game $G$) already determine the payoff by $u$, which is either $2^t$ or 0, and we let $\sigma^{*}$ choose $\phi\equiv 2^t$ or $\phi\equiv 0$, respectively.
\end{itemize}

Thus, at each history $h$ in the game $G$, the strategy $\sigma^{*}$ induces a function $\phi(h)\in\Phi$. Note that there is no general upper bound for the values of $\phi(h)$, $h\in H$, due to cases [2.2] and [3].

Let $\sigma$ be as in the proof, i.e., let $\sigma$ be a strategy of player 1 such that, at each history $h$, the mixed action $\sigma(h)\in \Delta(A)$ is optimal in the one-shot game ${\cal O}(\phi(h))$. Thus, $\sigma(h)$ is arbitrary, except in case [2.2] where $\sigma(h)$ plays each action with probability $\frac{1}{2}$. It is straightforward to see that $\sigma$ satisfies the requirement of Claim 1: $\E_{\sigma,\tau}[u]\geq 1> w$ 
for all strategies $\tau$ of player 2. $\blacklozenge$
\end{example}

\noindent\textbf{Summary of the differences between the original proof and our extension.}
\black

Our proof of Theorem \ref{theorem-unbdet} followed the proof of Maitra and Sudderth [1998] for the case of a bounded payoff function with some crucial differences to handle unbounded payoffs, which we highlight now. 

When the payoff function is bounded above, the same bound could be used in the definition of the auxiliary game $\Gamma(w)$ to restrict the continuation payoffs proposed by player I. Lacking any such upper bound, we leave the functions $\phi_{t}$ unconstrained from above. This triggers the main point of departure from Maitra and Sudderth [1998]: in the proof of claim 1, there is no longer a uniform upper bound on the submartingale $Y_{t}$, and consequently, we are unable to use Doob's martingale convergence theorems. Instead, we rely on Theorem \ref{theorem-unbsubmart-limsup}.

To assure that the submartingale $Y_{t}$ is pathwise-bounded, we have modified the winning condition of the auxiliary game by replacing the limit inferior by the limit superior. This ensures that, whatever the moves of player II, the winning strategy of player I produces a bounded sequence of continuation payoffs. This guarantees pathwise-boundedness of the submartingale in question.  

In the proof of Claim 2, the absence of an upper bound on player I's choice of continuation payoff matrices works to our advantage. We remarked (see the paragraph following the proof of Lemma \ref{lemma-claim2u}) that at each consistent history player II has a consistent action. This fact would not be true had there been an upper bound on Player I's promises of continuation payoffs. In particular, this claim is not valid in the original proof of Maitra and Sudderth [1998]. The intuition is the following. 

Suppose to the contrary that player II has no consistent actions. This means that for each action $b \in B$ there is an action $a \in A$ such that the action pair $(a,b)$ is never used by an optimal strategy of \black player II at the given stage as a response to any move of player I. Knowing this, player I has an incentive to promise a sufficiently high continuation payoff for these ``unused" action profiles, and offer zero as a continuation payoff on the profiles that can effectively be chosen by player II. Such ``empty promises", i.e., high continuation payoffs on unused action profiles, blow up the value of the resulting one-shot game. This renders the payoff matrix a legal move for player I. Once proposed, player II's strategy will be forced to pick a continuation payoff of zero. This makes the task of defeating player II in the ensuing game trivial: proposing zero henceforth will do the work. 

{Thus, we define the strategy of player 2 in the original Blackwell game to always be supported on the set of consistent actions. This ensures that the runs of the Blackwell game never encounter an inconsistent history, irrespective of the moves of player 1. For this reason, inconsistent histories do not play any role in the proof of Lemma \ref{lemma-claim2:super}.}

The arguments outlined above clearly rely on the absence of an upper bound on promised continuation payoffs.

\subsection{The proof of Theorem \ref{theorem-noexp}}\label{sec-prnoexp}

Consider a two-sidedly unbounded Blackwell game $G=(A,B,u)$. 
Let $\overline H$ denote the set of histories $h$ such that, in the subgame
that starts
at $h$, the set of possible payoffs is unbounded above:
\[\sup_{r\in\mR,\ r\succ h}\,u(r)\,=\,\infty.\]
Similarly, let $\underline H$ denote the set of histories $h$ such that, in the subgame
that starts 
 at $h$, the set of possible payoffs is unbounded below:
\[\inf_{r\in\mR,\ r\succ h}\,u(r)\,=\,-\infty.\]

\noindent\textbf{Showing that $G$ satisfies at least one of two properties.} We argue that, in the game $G$, at least one of the following two (not exclusive) \black properties holds:
\begin{itemize}
    \item[{[1]}] There is a run $r\in\mR$ such that $r_{\leq t}\in \overline{H}\cap \underline{H}$ for all stages $t\in\N$. (Recall that $r_{\leq t}$ is the history consisting of the actions in $r$ up to stage $t$.)
    \item[{[2]}] There is a history $h\in H_t$ at some stage $t\in\N$ and two different action pairs $(\overline{a},\overline{b})$ and $(\underline{a},\underline{b})$, i.e., $\overline{a}\neq \underline{a}$ or $\overline{b}\neq \underline{b}$, such that $(h,\overline{a},\overline{b})\in \overline H$ and $(h,\underline{a},\underline{b})\in \underline H$.  
\end{itemize}
Indeed, suppose that property [2] does not hold. We show that property [1] holds. 
Consider the histories at stage 
1,
\black i.e., the action pairs in $A\times B$. Since the payoff function $u$ is unbounded both above and below and the set $A\times B$ is finite, $\overline H$ must contain an action pair $(\overline{a},\overline{b})$, and $\underline H$ must also contain an action pair $(\underline{a},\underline{b})$. Because property [2] does not hold, we have $(\overline{a},\overline{b})=(\underline{a},\underline{b})$; let us denote this action pair as $(a_0,b_0)$. Thus, $(a_0,b_0)\in \overline H\cap \underline H$. 
Continuing in the subgame at $(a_0,b_0)$, $\overline H$ must contain a history of the form $(a_0,b_0,\overline{a},\overline{b})$, and $\underline H$ must contain a history of the form $(a_0,b_0,\underline{a},\underline{b})$. 
Once again, because property [2] does not hold, these two histories coincide; let us denote this history as $(a_0,b_0,a_1,b_1)$. Continuing this way, we obtain a run $r$ satisfying property [1].\smallskip

\noindent\textbf{The proof of Theorem \ref{theorem-noexp} when $G$ satisfies property [1].} Assume that $G$ satisfies property [1], and let $r^*$ denote a run as in property [1]. We say that a run $r\in\mR$ deviates from $r^*$ at stage $t$ if 
$r$ and $r^*$
differ at stage $t$ for the first time. 
Each run $r\neq r^*$ deviates from $r^*$ in some stage. In particular, if $u(r)\neq u(r^*)$, then $r$ deviates from $r^*$ in some stage.

Let $L=|A\times B|$ denote the number of action pairs. 
For every integer $k$, 
let $\mR_{\geq k}$ denote the set of runs $r\in\mR$ such that $u(r)\geq k$, and let $\mR_{\leq k}$ denote the set of runs $r\in\mR$ such that $u(r)\leq k$. 

Now we define the strategy profile $(\sigma,\tau)$.
\begin{itemize}
    \item[{[1]}] The strategy profile $(\sigma,\tau)$ follows $r^*$
    (plays the corresponding action pair) until the first stage $t_1$ with the following property: there is a run $r_1\in \mR_{\geq L}$ that deviates from $r^*$ at stage $t_1$. 
    Such a stage $t_1$ exists by property [1]. At stage $t_1$, let $\sigma$ and $\tau$ be fully random: $\sigma$ chooses each action in $A$ with probability $\frac{1}{|A|}$ and $\tau$ chooses each action in $B$ with probability $\frac{1}{|B|}$. Thus, at stage $t_1$, we have three cases.
    \begin{itemize}
    \item[{[1.1]}] If the action pair along $r^*$ is chosen, then we continue in step 2 below. This case happens with probability $\frac{1}{L}$.
    \item[{[1.2]}] If the action pair along $r_1$ is chosen, then $(\sigma,\tau)$ follows $r_1$ in the remaining game. This happens with probability $\frac{1}{L}$ and the payoff in this case is $u(r_1)\geq L$.
    \item[{[1.3]}] If any other action pair is chosen, then $(\sigma,\tau)$ is arbitrary in the remaining game.
\end{itemize}
Due to case [1.2], we have $\E_{\sigma,\tau}[u^+]\geq \frac{1}{L}\cdot L=1$.
\item[{[2]}] Assume that case [1.1] occurred. Then, after stage $t_1$, the strategy profile $(\sigma,\tau)$ follows $r^*$ until the first stage $t_2>t_1$ with the following property: there is a run $r_2\in \mR_{\leq -L^2}$ that deviates from $r^*$ at stage $t_2$. Once again, such a stage $t_2$ exists by property [1]. At stage $t_2$, let $\sigma$ and $\tau$ be fully random. At stage $t_2$, we have again three cases.
    \begin{itemize}
    \item[{[2.1]}] If the action pair along $r^*$ is chosen, then we continue in step 3 below.
    \item[{[2.2]}] If the action pair along $r_2$ is chosen, then $(\sigma,\tau)$ follows $r_2$ in the remaining game. This happens (including the randomization in step 1) with probability $\frac{1}{L^2}$ and the payoff in this case is $u(r_2)\leq -L^2$.
    \item[{[2.3]}] If any other action pair is chosen, then $(\sigma,\tau)$ is arbitrary in the remaining game.
\end{itemize}
Due to case [2.2], we have $\E_{\sigma,\tau}[u^-]\leq \frac{1}{L^2}\cdot (-L^2)=-1$.
\item[{[3]}] Assume that case [2.1] occurred. Then, similarly to step 1, $(\sigma,\tau)$ follows $r^*$
until the first stage $t_3>t_2$ with the following property: there is a run $r_3\in \mR_{\geq L^3}$ that deviates from $r^*$ at stage $t_3$. And then similarly to step 1, we have $\E_{\sigma,\tau}[u^+]\geq 1+\frac{1}{L^3}\cdot L^3=2$.
\item[{[4]}] Similarly to step 2, $(\sigma,\tau)$ follows $r^*$
until the first stage $t_4>t_3$ with the following property: there is a run $r_4\in \mR_{\leq -L^4}$ that deviates from $r^*$ at stage $t_4$. And then similarly to step 2, we have $\E_{\sigma,\tau}[u^-]\leq -1-\frac{1}{L^4}\cdot L^4=-2$.
\item[{[5]}] The description of $(\sigma,\tau)$ continues similarly.
\end{itemize}
By construction, $\E_{\sigma,\tau}[u^+]=\infty$ and $\E_{\sigma,\tau}[u^-]=-\infty$, as desired.\medskip

\noindent\textbf{The proof of Theorem \ref{theorem-noexp} when \(G\) satisfies property [2].} Let \(h\in H_t\) and the action pairs $(\overline a,\overline b)$ and $(\underline a,\underline b)$ be as in property~[2]. We adapt the construction of the previous case. Since \(A\) and \(B\) are finite, a standard finite-branching argument yields a run \(r^+\) extending 
\((h,\overline a,\overline b)\) such that every finite prefix of \(r^+\) extending \((h,\overline a,\overline b)\) belongs to \(\overline H\). Similarly, there is a run \(r^-\) extending \((h,\underline a,\underline b)\) such that every finite prefix of \(r^-\) extending \((h,\underline a,\underline b)\) belongs to \(\underline H\). 
Since \[ (\overline a,\overline b)\neq(\underline a,\underline b), \] the runs \(r^+\) and \(r^-\) are distinct. Let \((\sigma,\tau)\) be a strategy profile defined as follows.
\begin{itemize} \item In the first \(t\) stages, \((\sigma,\tau)\) follows \(h\). \item At stage \(t\), both players randomize uniformly over their action sets. \item If the action pair \((\overline a,\overline b)\) is selected, then in the continuation game we use the construction from the case of property~[1], retaining only the phases corresponding to positive payoffs and using \(r^+\) as the reference run. \item If the action pair \((\underline a,\underline b)\) is selected, then in the continuation game we use the analogous construction retaining only the phases corresponding to negative payoffs and using \(r^-\) as the reference run. \item If any other action pair is selected, the strategies are defined arbitrarily thereafter. \end{itemize}
As in the preceding construction, the positive branch yields \(\E_{\sigma,\tau}[u^+]=\infty\), while the negative branch yields \(\E_{\sigma,\tau}[u^-]=-\infty\), as desired. 
{\small $\blacksquare$}

\subsection{The proof of Theorem \ref{theorem-payoffinf}}\label{sec-prpayoffinf}

The proof follows the same lines as the proof of Theorem~\ref{theorem-unbdet} with the following adaptation.
The winning set of player~I in the game with perfect information is defined as follows: 
A run $(\phi_0,a_0,b_0,\phi_1,a_1,b_1,\ldots)$ of the game $\Gamma(w)$ is declared to be winning for player I if
$\limsup_{t\to\infty} \phi_t(a_t,b_t) < \infty$ and 
$u(a_0,b_0,a_1,b_1,\ldots)\,\geq\, \limsup_{t\to\infty} \phi_t(a_t,b_t)$. 

As in the proof of Theorem~\ref{theorem-unbdet},
this definition guarantees that if player~I has a winning strategy in the auxiliary game $\Gamma(w)$,
then player~1 can guarantee $w$ in the original game.
Indeed, let $\sigma$ be the strategy in $G$ defined for player~1 using a winning strategy $\sigma^*$ of player~I in $\Gamma(w)$.
Since $\sigma^*$ is winning in the auxiliary game, 
for every run of the auxiliary game consistent with $\sigma^*$,   
we have $\limsup_{t\to\infty} \phi_t(a_t,b_t) < \infty$. Hence we can apply Theorem~\ref{theorem-unbsubmart-limsup}  as we did in the proof of Theorem~\ref{theorem-unbdet}.

The proof for player~2 is not affected by this change:
if player~II wins the auxiliary game $\Gamma(w)$, 
then under such a winning strategy,
for every run $(\phi_0,a_0,b_0,\phi_1,a_1,b_1,\ldots)$ of the game $\Gamma(w)$,
one of the following holds:
\begin{itemize}
\item $\limsup_{t\to\infty} \phi_t(a_t,b_t) = \infty$, or
\item 
$u(a_0,b_0,a_1,b_1,\ldots)\,<\, \limsup_{t\to\infty} \phi_t(a_t,b_t)$.
\end{itemize}
In both cases, $u(a_0,b_0,a_1,b_1,\ldots)\,\leq\, \limsup_{t\to\infty} \phi_t(a_t,b_t)$,
and so the argument delineated in the proof of Theorem~\ref{theorem-unbdet} goes through. {\small $\blacksquare$}

%\item 
%The adapted definition of the winning set of player~I in the auxiliary game affects the proof that if player~II wins the auxiliary game $\Gamma(v)$, 
%then she can guarantee $v+\delta$ in $\Gamma$.
%This is so because it is no longer true that 
%$u(a_0,b_0,a_1,b_1,\ldots) \leq \limsup_{t\to\infty} \phi_t(a_t,b_t)$.
%Indeed, when player~I loses,
%it might happen that $u(a_0,b_0,a_1,b_1,\ldots) = \infty$

%To overcome this difficulty, note that since $(\phi_t(a_t,b_t))_{t \in \N}$ is a supermartingale bounded below,
%we have 
%$\prob( \limsup_{t\to\infty} \phi_t(a_t,b_t) = \infty) = 0$.
%Since player~II wins the auxiliary game,
%this implies that 
%$\prob(u(a_0,b_0,a_1,b_1,\ldots) \leq \limsup_{t\to\infty} \phi_t(a_t,b_t)) = 1$,
%and hence
%$\E[u(a_0,b_0,a_1,b_1,\ldots)] \leq \E[\limsup_{t\to\infty} \phi_t(a_t,b_t) \leq v+\delta$,
%which shows that player~2 guarantees $v+\delta$ in $\Gamma$.

\subsection{The proof of Theorem \ref{theorem-pnas}}\label{sec-prpnas}

The proof is an adaptation of the proof of Ashkenazi-Golan, Flesch, Predtetchinski, and Solan [2022],
and uses Theorem \ref{theorem-unbdet} and the proof techniques in Section \ref{sec-extendMartin}.
We will explain the differences between the proofs.

Consider a multiplayer repeated game $G$ as in Theorem \ref{theorem-pnas} and let $\ep>0$. 
The minmax value of player $i\in I$ is defined as 
\[\overline v_i\,:=\,\inf_{\vec \sigma_{-i}}\,\sup_{\sigma_i}\,\E_{\vec \sigma_{-i},\sigma_i}[u_i],\]
which is, intuitively, the highest expected payoff that player $i$ can defend against any strategy profile of her opponents. Condition [C1] of Theorem \ref{theorem-pnas} ensures that the minmax value of any player is equal to her minmax value in any subgame of $G$.

Let $I_\infty$ denote the set of players whose minmax value is equal to infinity:
\[I_\infty\,:=\,\{i\in I\colon \overline v_{i}=\infty\}.\]

Assume first that $I_\infty=\emptyset$. 
Then, similarly to the proof of Ashkenazi-Golan, Flesch, Predtetchinski and Solan [2022], based on Theorem \ref{theorem-unbdet}, and the proof techniques in Section \ref{sec-extendMartin},  
there exists 
a run
$r^*$ such that $u_i(r^*) \geq \overline v_i - \frac{\ep}{2}$ for every $i \in I$.
The following strategy profile is an $\ep$-equilibrium: The players are supposed to follow the run $r^*$, i.e., 
as long as no player deviates,
each player 
follows 
$r^*$. 
If a player deviates, say player $i$, then her opponents punish her by switching to a strategy profile that makes sure her payoff is not more than $\overline v_i+\frac{\ep}{2}$. 

Now suppose that $I_\infty\neq\emptyset$. Assume that $1\in I_\infty$, i.e., $\overline v_1=\infty$.
Since $u_1$ is finite,
this implies that 
$|A_1|\geq 2$. For each $n\in\N$, let $w_n=(w_{n,i})_{i\in I}\in(\R\cup \{-\infty\})\black^I$ be such that:
\begin{itemize}
    \item $w_{n,i}=\overline v_i-\frac{\ep}{2}$ if $\overline v_i \in \R$.
\item $w_{n,i} = -\infty$ if $\overline v_i = -\infty$.\black
    \item $\,w_{n,i}=2^n\black$ for each player $i\in I_\infty$.
\end{itemize} 
For each $n\in\N$, the construction in Ashkenazi-Golan, Flesch, Predtetchinski, and Solan [2022] restricted to the players in $\{i \in I \colon \overline v_i > -\infty\}$ produces \black a run $r_n\in \vec A^\N$ such that
$u_i(r_n)\,\geq\,w_{n,i}$, 
for every $i\in I$.

We argue that the following strategy profile is an $\ep$-equilibrium. Take two distinct actions $a_1,a'_1\in A_1$ for player 1. 
At each stage, player 1 selects action $a_1$ with probability $\frac{1}{2}$ and action $a'_1$ with probability $\frac{1}{2}$, until she selects $a'_1$. This will eventually happen with probability 1, say in stage $t^*$. Until the stage $t^*$, the other players play arbitrary actions. From stage $t^*+1$ and on, all the players follow the part of the run $r_{t^*+1}$ .\black 

Since the payoff functions are tail-measurable, the payoff for each player $i\in I\setminus I_\infty$ is $u_i(r_{t^*+1})\geq w_{t^*+1,i}=\overline{v}_i-\frac{\ep}{2}$, and the payoff for each player $i\in I_\infty$ is $u_i(r_{t^*+1})\geq 2^{t^*+1}$. Moreover, as $t^*=t$ has probability $\frac{1}{2^{t+1}}$ for any stage $t$, the expected payoff for each player $i\in I_\infty$ is infinity, and these players do not have an incentive to deviate.
To make sure that the players in $I\setminus I_\infty$ have no profitable deviation, we add a threat of punishment: 
If such a player
deviates, say player $i$, then from the following stage her opponents switch to a strategy profile that makes sure her payoff is not more than $\overline v_i+\frac{\ep}{2}$ 
(if $\overline v_i > -\infty$)
and not more than $u_i(r_{t^*+1})$
(if $\overline v_i = -\infty$). Note that since until time $t^*$ players $I \setminus \{1\}$ play arbitrarily, such a deviation can occur only after stage $t^*$, so that $r_{t^*+1}$ is known when deviation occurs.
\black
{\small $\blacksquare$}

\subsection{The proof of Theorem \ref{cor-appwinningset}}\label{sec-prappwinningset}

We only need to show that [C1] implies [C2]. So, assume [C1]. Consider the Blackwell game $G'=(A,B,u')$ in which $u'(r)=\infty$ if $r\in W$ and $u'(r)=0$ if $r\in\mR\setminus W$. 
In particular, $\E_{\sigma,\tau}[u'] \in \{0,\infty\}$ for every strategy pair $(\sigma,\tau)$.
By Theorem \ref{theorem-payoffinf}, the game $G'$ has a value $v'$, which can only be $v'=0$ or $v'=\infty$.
By [C1], we must have $v'=0$. Hence, by the definition of the value, for a fixed \black $\ep>0$, player 2 has an $\ep$-optimal strategy $\tau$, i.e., $\E_{\sigma,\tau}[u']\leq \ep$ for all strategies $\sigma$ of player 1.
This implies that, for every $\sigma$, we have $\E_{\sigma,\tau}[u']=0$, and hence $\P_{\sigma,\tau}[W]=0$. \black
Thus, [C2] holds. {\small $\blacksquare$}

\section{Concluding remarks}\label{sec-conc}

\noindent\textbf{Extensions to stochastic games.} We discuss extensions of our results to the setting of stochastic games, namely Blackwell games with an underlying state space. More precisely, we endow a Blackwell game $G$ as in Definition \ref{def-blgame} with a finite  state space $S$ and a transition function $\rho:S\times A\times B\to\Delta(S)$ that assigns a probability measure $\rho(s,a,b)$ on $S$ to each state $s\in S$ and action pair $(a,b)\in A\times B$. The payoff function of the stochastic game is a Borel-measurable function $u:(S\times A\times B)^\N\to\R$.

The stochastic game is played in stages in $\N$. 
The play starts in a given initial state $s_0 \in S$.
At each stage $t\in\N$, player~1 selects an action $a_t\in A$ and player~2 selects an action $b_t\in B$, simultaneously with each other. Then, the state $s_{t+1}$ for stage $t+1$ is drawn from the distribution $\rho(s_t,a_t,b_t)$ and is observed by both players. The payoff depends on the infinite sequence of states and actions, and is given by $u(s_0,a_0,b_0,s_1,a_1,b_1,\ldots)$.

Theorems \ref{theorem-unbdet} and \ref{theorem-payoffinf} extend to stochastic games in the same way that Maitra and Sudderth [1998] extended Martin's [1998] result. Theorem \ref{theorem-noexp} implies that determinacy cannot be defined in the classical way for Blackwell games with two-sidedly unbounded payoffs, and hence the same is true for the larger class of stochastic games. The extension of Theorem \ref{theorem-pnas} to stochastic games remains an open problem, as such an extension is not known even for bounded payoffs (for a recent result on two-player stochastic games, we refer to Flesch and Solan [2023]). Finally, Theorem \ref{cor-appwinningset} extends to stochastic games, by applying the extension of Theorem \ref{theorem-payoffinf} to these games.\medskip

\noindent\textbf{An alternative winning condition for the auxiliary game $\Gamma(w)$.} 
%We would like to share an unexplored idea. 
In Section \ref{sec-extendMartin}, we defined the auxiliary game $\Gamma(w)$. In each stage $t\in\N$ of this game, player I selects a function $\phi_t\in\Phi$ such that 
$\val(\phi_0)\geq w$, and 
$\val(\phi_t)\geq \phi_{t-1}(a_{t-1},b_{t-1})$ for $t\geq 1$. In view of the winning condition of player I specified in \Eqref{eq-Iwins}, it is in player I's interest to choose the functions $\phi_t$ as small as possible. 

This suggests the idea of strengthening the winning condition of player I by, in addition to \Eqref{eq-Iwins}, requiring that:
\begin{itemize}
    \item[(i)] At stage $t=0$, we have $\val(\phi_0)=w$ and there is a mixed action $x\in\Delta(A)$ such that $\sum_{a\in A}x(a)\cdot\phi_0(a,b)=w$ for all $b\in B$. In other words, $x$ is an optimal mixed action and the expected value of $\phi_0$ under $x$ is equal to $w$, regardless of the action $b$.
    \item[(ii)] Similarly, at each stage $t\geq 1$, we have $\val(\phi_t)=\phi_{t-1}(a_{t-1},b_{t-1})$ and there is a mixed action $x\in\Delta(A)$ such that $\sum_{a\in A}x(a)\cdot\phi_t(a,b)=\phi_{t-1}(a_{t-1},b_{t-1})$ for all $b\in B$.
\end{itemize}
This strengthening does not hurt player I. Indeed, consider stage $t=0$; the argument is similar for any stage $t\geq 1$. Let $\phi'_0\in\Phi$ be such that $\val(\phi'_0)\geq w$. Then, there is $\phi''_0\in\Phi$ such that $\phi''_0\leq \phi'_0$ and $\val(\phi''_0)=w$. This implies that there is a mixed action $x\in\Delta(A)$ such that $\sum_{a\in A}x(a)\cdot\phi''_0(a,b)\geq w$ for all $b\in B$. For each $b\in B$ with $\sum_{a\in A}x(a)\cdot\phi''_0(a,b)>w$, we can lower the values $\phi''_0(a,b)$, $a\in A$, to obtain a function $\phi_0\leq \phi''_0$ that satisfies (i). 

This new winning condition of player I would imply that, in the proof of Claim 1 in Section \ref{sec-extendMartin}, the strategy $\sigma$ of player 1 can be chosen in such a way that, for any strategy $\tau$ of player 2, the process $(Y_t)_{t=0}^\infty$ is a $\P_{\sigma,\tau}$-martingale, and not only a $\P_{\sigma,\tau}$-submartingale.
We hope that this modification can be used to derive additional results on Blackwell games.
\medskip

\noindent\textbf{Summary.} We extended the determinacy result of Martin [1998] to Blackwell games where the payoff function is one-sidedly unbounded, that is, when it is bounded below but unbounded above, or bounded above but unbounded below. We showed that our result remains valid even when the payoff is allowed to take the values infinity or minus infinity.

We discussed two applications of our results. In the first application, we considered multiplayer repeated games with one-sidedly unbounded and tail-measurable payoffs, and showed that they admit an $\ep$-equilibrium, for all $\ep>0$. It is an interesting question for future research whether these games admit a subgame-perfect $\ep$-equilibrium, i.e., a strategy profile that induces an $\ep$-equilibrium in each subgame. 
As a partial result in this direction, there are $\ep$-equilibria with the following property: if a player's minmax value is equal to infinity, this player has no profitable deviation in any subgame. This can be achieved with a construction that is more subtle than the one in the proof of Theorem \ref{theorem-pnas}. 

In the second application, we considered win-lose Blackwell games, and proved that a player has an almost surely winning strategy if and only if the opponent has no positive winning strategy.
Even though the payoffs are bounded, 
this result does not follow directly from the determinacy theorem of Martin [1998].

When the payoff function of the Blackwell game is unbounded both below and above, as we showed, there exists a strategy profile under which the expected payoff is not well defined, and hence determinacy of such games cannot be defined in the classical way. An interesting question for future research is to try to define a more permissive notion of the value, which exists under some natural conditions.\medskip

\noindent\textbf{Disclosure of AI assistance.} The authors used ChatGPT (OpenAI) and Gemini to assist with the presentation of parts of the manuscript, reviewing mathematical arguments, identifying potential gaps, exploring possible corrections, and editing the manuscript and its LaTeX source.
The tools also suggested alternative arguments, which the authors did not use.
The authors take full responsibility for the mathematical results and the final text.

\section*{References}

%\noindent Al\'{o}s-Ferrer C and Ritzberger K [2016]. \textit{The Theory of Extensive Form Games}. Springer.\medskip

 \noindent Apt KR, Gr\"{a}del E (eds.) [2011]: \textit{Lectures in Game Theory for Computer Scientists}. Cambridge University Press, Cambridge.\medskip

\noindent Ashkenazi-Golan G, Flesch J, Predtetchinski A, Solan E [2022]: Existence of equilibria in
repeated games with long-run payoffs. \textit{Proceedings of the National Academy of Sciences
of the United States of America 119}, e2105867119.\medskip

\noindent Blackwell D [1969]: Infinite $G_\delta$-games with imperfect information. \textit{Applicationes Mathematicae} 1, 99--101.\medskip

\noindent Bose S, Ibsen-Jensen R, Purser D, Totzke P, Vandenhove P [2024]. The power of counting steps in quantitative games. Preprint arXiv:2406.17482.\medskip

\noindent Brázdil T, Kučera A, Novotný P [2012]: Determinacy in stochastic games with unbounded payoff functions. In: \textit{International Doctoral Workshop on Mathematical and Engineering Methods in Computer Science} (pp. 94--105). Springer, Berlin.\medskip

\noindent Brihaye T, Bruyère V, Reghem G [2023]: Quantitative reachability Stackelberg-pareto synthesis is NEXPTIME-complete. In: \textit{International Conference on Reachability Problems} (pp. 70--84). Cham: Springer Nature Switzerland.\medskip

\noindent Chatterjee K, Henzinger TA [2012]: A survey of stochastic $\omega$-regular games. \textit{Journal of Computer and System Sciences} 78, 394--413.\medskip

\noindent Chatterjee K, Ibsen-Jensen R [2015]. Qualitative analysis of concurrent mean-payoff games. \textit{Information and Computation} 242, 2--24.\medskip

%\noindent Durrett R [2019]. \textit{Probability: Theory and Examples} (Vol. 49). Cambridge university press.\medskip

\noindent Filar J, Vrieze K [2012]. \textit{Competitive Markov Decision Processes}. Springer Science \& Business Media.\medskip

\noindent Flesch J, Predtetchinski A, Sudderth W [2020]. Positive zero-sum stochastic games with countable state and action spaces. \textit{Applied Mathematics \& Optimization}, 82(2), 499--516.\medskip

\noindent Flesch J, Solan E [2023]: Equilibrium in two-player stochastic games with shift-invariant
payoffs. \textit{Journal de Math\`{e}matiques Pures et Appliqu\`{e}es} 179, 68--122.\medskip

\noindent Flesch J, Solan E [2024]: Stochastic games with general payoff functions. \textit{Mathematics of
Operations Research} 49, 1349--1371.\medskip

\noindent Ja\'{s}kiewicz A, Nowak AS [2011]: Stochastic games with unbounded payoffs: Applications to robust control in economics. \textit{Dynamic Games and Applications}, 1(2), 253--279.\medskip

\noindent Ja\'{s}kiewicz A, Nowak AS [2016]: Zero-Sum Stochastic Games. \textit{Handbook of Dynamic Game Theory}, pp. 1--65. Springer, Berlin.\medskip

\noindent Kiefer S, Mayr R, Shirmohammadi M, Wojtczak D [2017]: On strong determinacy of countable stochastic games. \textit{32nd Annual ACM/IEEE Symposium on Logic in Computer Science (LICS)}. IEEE.\medskip

\noindent Maitra A, Sudderth W [1998]. Finitely additive stochastic games with Borel measurable payoffs. \textit{International Journal of Game Theory} 27, 257--267.\medskip

\noindent Martin DA [1975]. Borel determinacy, \textit{Annals of Mathematics}, {102}(2), 363--371.\medskip

\noindent Martin DA [1998].
The determinacy of Blackwell games,
\textit{Journal of Symbolic Logic}, {63}(4), 1565--1581.\medskip

%\noindent Mertens J-F [1987]: Repeated games, in \textit{Proceedings of the International Congress of Mathematicians}. Vols. 1, 2, American Mathematical Society, Providence, RI, pp. 1528–1577.\medskip

%\noindent Puterman  ML [2014]. \textit{Markov Decision Processes: Discrete Stochastic Dynamic Programming}. John Wiley \& Sons.\medskip

\noindent Solan E [2025]. \textit{Borel Games}. CRC Press.\medskip

\noindent Sylenko I [2022]: On a special case of non-symmetric resource extraction games with unbounded payoffs. \textit{An International Journal of Optimization and Control}, 12(1), 1--7.\medskip
\end{document}